\documentclass[11pt, reqno]{amsart}
\usepackage{amssymb,amsmath,epsfig,mathrsfs, enumerate, xparse, mathtools}
\usepackage[pagewise]{lineno}

\usepackage[pagebackref,colorlinks=true,linkcolor=blue,citecolor=blue]{hyperref}

\usepackage[nodisplayskipstretch]{setspace}
\usepackage{graphicx}\usepackage[normalem]{ulem}
\usepackage{fancyhdr}

\usepackage[margin=2.5cm]{geometry}
\usepackage{hyperref}
\hypersetup{
 colorlinks   = true,
 urlcolor     = blue,
 linkcolor    = blue,
 citecolor   = red ,
 bookmarksopen=true
}

\usepackage[shortlabels]{enumitem}
\usepackage{cleveref}

\theoremstyle{plain}
\newtheorem{thrm}{Theorem}[section]
\newtheorem{lemma}[thrm]{Lemma}
\newtheorem{prop}[thrm]{Proposition}
\newtheorem{cor}[thrm]{Corollary}
\newtheorem{rmrk}[thrm]{Remark}
\newtheorem{dfn}[thrm]{Definition}

\usepackage[usenames,dvipsnames]{xcolor}

\allowdisplaybreaks
\begin{document}
	\newcommand{\sn}{\mathbb{S}^{n-1}}
	\newcommand{\SL}{\mathcal L^{1,p}( D)}
	\newcommand{\Lp}{L^p( Dega)}
	\newcommand{\CO}{C^\infty_0( \Omega)}
	\newcommand{\Rn}{\mathbb R^n}
	\newcommand{\Rm}{\mathbb R^m}
	\newcommand{\R}{\mathbb R}
	\newcommand{\Om}{\Omega}
	\newcommand{\Hn}{\mathbb H^n}
	\newcommand{\A}{\alpha }
	\newcommand{\B}{\beta}
	\newcommand{\eps}{\ve}
	\newcommand{\BVX}{BV_X(\Omega)}
	\newcommand{\p}{\partial}
	\newcommand{\IO}{\int_\Omega}
	\newcommand{\bG}{\boldsymbol{G}}
	\newcommand{\bg}{\mathfrak g}
	\newcommand{\bz}{\mathfrak z}
	\newcommand{\bv}{\mathfrak v}
	\newcommand{\Bux}{\mbox{Box}}
	\newcommand{\e}{\ve}
	\newcommand{\X}{\mathcal X}
	\newcommand{\Y}{\mathcal Y}
	\newcommand{\Z}{\mathcal Z}
	\newcommand{\la}{\lambda}
	\newcommand{\vf}{\varphi}
	\newcommand{\rhh}{|\nabla_H \rho|}
	\newcommand{\Ba}{\mathcal{B}_\beta}
	\newcommand{\Za}{Z_\beta}
	\newcommand{\ra}{\rho_\beta}
	\newcommand{\n}{\nabla}
	\newcommand{\vt}{\vartheta}
	\newcommand{\its}{\int_{\{y=0\}}}
	\newcommand{\py}{\partial_y^a}

	\numberwithin{equation}{section}

	\newcommand{\RN} {\mathbb{R}^N}
	\newcommand{\Sob}{S^{1,p}(\Omega)}
	\newcommand{\Dxk}{\frac{\partial}{\partial x_k}}
	\newcommand{\Co}{C^\infty_0(\Omega)}
	\newcommand{\Je}{J_\ve}
	\newcommand{\beq}{\begin{equation}}
		\newcommand{\bea}[1]{\begin{array}{#1} }
			\newcommand{\eeq}{ \end{equation}}
		\newcommand{\ea}{ \end{array}}
	\newcommand{\eh}{\ve h}
	\newcommand{\Dxi}{\frac{\partial}{\partial x_{i}}}
	\newcommand{\Dyi}{\frac{\partial}{\partial y_{i}}}
	\newcommand{\Dt}{\frac{\partial}{\partial t}}
	\newcommand{\aBa}{(\alpha+1)B}
	\newcommand{\GF}{\psi^{1+\frac{1}{2\alpha}}}
	\newcommand{\GS}{\psi^{\frac12}}
	\newcommand{\HFF}{\frac{\psi}{\rho}}
	\newcommand{\HSS}{\frac{\psi}{\rho}}
	\newcommand{\HFS}{\rho\psi^{\frac12-\frac{1}{2\alpha}}}
	\newcommand{\HSF}{\frac{\psi^{\frac32+\frac{1}{2\alpha}}}{\rho}}
	\newcommand{\AF}{\rho}
	\newcommand{\AR}{\rho{\psi}^{\frac{1}{2}+\frac{1}{2\alpha}}}
	\newcommand{\PF}{\alpha\frac{\psi}{|x|}}
	\newcommand{\PS}{\alpha\frac{\psi}{\rho}}
	\newcommand{\ds}{\displaystyle}
	\newcommand{\Zt}{{\mathcal Z}^{t}}
	\newcommand{\XPSI}{2\alpha\psi \begin{pmatrix} \frac{x}{\left< x \right>^2}\\ 0 \end{pmatrix} - 2\alpha\frac{{\psi}^2}{\rho^2}\begin{pmatrix} x \\ (\alpha +1)|x|^{-\alpha}y \end{pmatrix}}
	\newcommand{\ZZ}{ \begin{pmatrix} xx^{t} & (\alpha + 1)|x|^{-\alpha}x y^{t}\\
			(\alpha + 1)|x|^{-\alpha}x^{t} y &   (\alpha + 1)^2  |x|^{-2\alpha}yy^{t}\end{pmatrix}}
	\newcommand{\norm}[1]{\lVert#1 \rVert}
	\newcommand{\ve}{\varepsilon}
	\newcommand{\D}{\operatorname{div}}
	\newcommand{\G}{\mathscr{G}}
	\newcommand{\w}{\tilde{w}}
	\newcommand{\s}{\sigma}

	\title[quantitative uniqueness etc.]{   Quantitative uniqueness for parabolic equations with singular potentials}

	\author{Vedansh Arya}
\address{Department of Mathematics, Indian Institute of Technology Kanpur,  Kanpur,  India}\email[Vedansh Arya]{vedansh@iitk.ac.in}

\author{Agnid Banerjee}
\address{School of Mathematical and Statistical Sciences\\ Arizona State University \\ Tempe, AZ 85287-1804\\USA}\email[Agnid Banerjee]{agnid.banerjee@asu.edu}

\author{Nicola Garofalo}
\address{School of Mathematical and Statistical Sciences\\ Arizona State University \\ Tempe, AZ 85287-1804\\USA}\email[Nicola Garofalo]{Nicola.Garofalo@asu.edu }

\begin{abstract}
We establish quantitative space-like vanishing order estimates for
solutions to variable-coefficient parabolic equations with
mixed-norm potentials $V\in L^{p,q}$ that may be complex-valued.
The exponent governing the dependence on the potential norm is
$(\frac32-\frac np-\frac2q)^{-1}$. As $p,q\to\infty$, it tends to
$2/3$, the Bourgain--Kenig exponent for the dependence on
$\|V\|_{L^\infty}$ in quantitative unique continuation for the
elliptic operator $\Delta+V$.
The proof combines an adaptation of the
Escauriaza--Fern\'andez--Vessella Carleman estimate with a
quantitative monotonicity-in-time estimate for singular potentials.
We also obtain Landis-type lower bounds for the spatial $L^2$ norm
at a fixed time for solutions to the heat equation with a
mixed-norm potential.
\end{abstract}
\maketitle

\tableofcontents
\section{Introduction}

We study quantitative unique continuation for solutions to the backward
parabolic equation
\begin{equation}\label{meq}
    u_t+\operatorname{div}(A(x,t)\nabla u)=V(x,t)u.
\end{equation}

For $x\in\mathbb R^n$ and $t\geq 0$, let $B_r(x)$ denote the ball of
radius $r$ centered at $x$, and set
\[
    Q_r(x,t)=B_r(x)\times[t,t+r^2].
\]
We write $B_r=B_r(0)$ and $Q_r=Q_r(0,0)$.

For the local result, we assume $n\geq 3$ and that $A$ is twice
continuously differentiable in $x$ and $t$ and uniformly elliptic, with
\[
    \Lambda^{-1}I\leq A(x,t)\leq\Lambda I
\]
for some $\Lambda>1$. We assume that $V\in L^{p,q}(Q_4)$ for a pair $(p,q)$ satisfying 
\begin{equation}\label{pq}
    \frac{n}{2p}+\frac1q<\frac12.
\end{equation}
On a cylinder $Q=B\times I$, we use the mixed norm
\[
    \|V\|_{L^{p,q}(Q)}
    =\big\|t\mapsto\|V(\cdot,t)\|_{L^p(B)}\big\|_{L^q(I)},
\]
with the usual essential supremum convention for an infinite exponent.
We write $\|V\|_{p,q}$ when the cylinder is clear from the context.
In the local result, universal constants depend only on
$n,p,q,\Lambda$ and the $C^2$ norm of $A$.

For a solution with $u(\cdot,0)\not\equiv0$ in $B_1$, set
\begin{equation}\label{theta}
    \Theta=
    \frac{\displaystyle\int_{Q_4}u^2(x,t)\,dx\,dt}
         {\displaystyle\int_{B_1}u^2(x,0)\,dx}.
\end{equation}

The following theorem gives a quantitative lower bound on the spatial
$L^2$ norm of $u(\cdot,0)$ on small balls.

\begin{thrm}\label{main}
    Let $u$ be a solution of \eqref{meq} in $Q_4$ such that
    $u(\cdot,0)\not\equiv 0$ in $B_1$. Then there exists a universal constant $N>0$ such that, for every $0<r\leq 1/2$,
    \begin{align}\label{df}
        \int_{B_r}u^2(x,0)\,dx
        \geq r^{\mathcal C}
        \int_{B_1}u^2(x,0)\,dx,
    \end{align}
    where
    \[
        \mathcal C =
        N\log(N\Theta)
        +N\left(\|V\|_{p,q}^{\kappa}+1\right),
    \]
    with $\Theta$ as in \eqref{theta} and
    \[
        \kappa =
        \frac{1}{\frac32-\frac np-\frac2q}.
    \]
    
\end{thrm}

The exponent $\kappa$ in Theorem~\ref{main} tends to $2/3$ as
$p,q\to\infty$. This is the power of the $L^\infty$ norm of the
potential in the Bourgain--Kenig estimate \cite{BK}. For the
admissible pairs in \eqref{pq}, Theorem~\ref{main} gives the
corresponding dependence on the mixed norm $\|V\|_{p,q}$.

In the elliptic eigenfunction setting, Donnelly and Fefferman
\cite{DF1,DF2} proved a vanishing order bound of order
$\sqrt{\lambda}$ for eigenfunctions of $-\Delta$ with eigenvalue
$\lambda$ on compact real-analytic manifolds. For examples concerning
the sharpness of elliptic decay bounds at infinity, see Meshkov
\cite{Me} for complex-valued potentials and \cite{FI} for real-valued
potentials. For quantitative uniqueness results for elliptic equations
with singular potentials, we refer to \cite{D1,DZh,WZ}.

In the parabolic setting, Koch and Tataru \cite{KT} established
qualitative strong unique continuation in the broader range
$\frac{n}{2p}+\frac1q\leq 1$ and under weaker regularity assumptions
on $A$. Theorem~\ref{main} gives an explicit bound on the space-like
vanishing order in terms of the mixed norm of the potential. For further
work on quantitative unique continuation and vanishing order, see
\cite{AB,ABG,BG1,Bk,BCa,BG2,CK,D,EV,Ku,Ku2,KL,KSW,LW,Ve,VV,Zhu1,Zhu2}.

A main ingredient in the proof is the quantitative monotonicity-in-time
estimate in Lemma~\ref{mon}. It gives a lower bound for the spatial
$L^2$ norm on a short interval of positive times in terms of the
time-zero norm. Its proof uses the Hardy inequality in Lemma~\ref{Hardy},
which follows from a Li--Yau type estimate for the fundamental solution.
The $C^2$ regularity of $A$ is used in obtaining this estimate.
We combine the time-monotonicity estimate with the weighted energy
inequality in Lemma~\ref{lem:energy} and the Carleman estimate
\eqref{carl} to obtain a doubling inequality at $t=0$.

We next apply these methods to a Landis-type problem for the equation
\begin{equation}\label{2nd}
    \Delta u+u_t=Vu
    \qquad\text{in }\mathbb R^n\times[0,T],\ \ \ \ \ T>0,
\end{equation}
where $V\in L^{p,q}(\mathbb R^n\times[0,T])$ and $(p,q)$ satisfies
\eqref{pq}. Motivated by the results of Escauriaza, Kenig, Ponce and
Vega \cite{EKPV}, we obtain lower bounds on the time-zero trace over
balls of radius $|y|/2$ and over unit balls, both centered at $y$.

\begin{thrm}\label{main1}
Let $u$ solve \eqref{2nd} and satisfy
\[
    |u(x,t)|\leq Me^{M|x|^2}.
\]
If $u(\cdot,0)\not\equiv 0$ in $B_1$, then there exists a constant
$N>1$, depending only on $n,p,q,M,T$, $\|V\|_{p,q}$, and
$\|u(\cdot,0)\|_{L^2(B_1)}$, such that, for every $|y|>N$,
\begin{equation}\label{estdes1}
    \int_{B_{|y|/2}(y)}u^2(x,0)\,dx\geq e^{-N|y|^2}
\end{equation}
and
\begin{equation}\label{estdes2}
    \int_{B_1(y)}u^2(x,0)\,dx\geq e^{-N|y|^2\log|y|}.
\end{equation}
\end{thrm}

\begin{cor}\label{main2}
Let $u$ solve \eqref{2nd} and satisfy the growth bound in
Theorem~\ref{main1}. If, for some $C>0$ and $\varepsilon>0$,
\[
    |u(x,0)|\leq Ce^{-|x|^{2+\varepsilon}},
\]
then $u(\cdot,0)\equiv 0$.
\end{cor}

Section~\ref{s:n} collects the preliminary estimates, including the
Hardy inequality and the Carleman estimate. In Section~\ref{s:1} we
prove Theorem~\ref{main} by establishing the weighted energy and
time-monotonicity estimates and deriving the time-zero doubling
inequality. Section~\ref{s:2} proves Theorem~\ref{main1} and
Corollary~\ref{main2} by rescaling. The Appendix supplies the interior
regularity estimate in Lemma~\ref{enl}.

\vskip 0.2in

\section{Preliminary results}\label{s:n}
	We write $X=(x,t)$ and $dX=dx\,dt$, and use $\nabla$ and
$\operatorname{div}$ for the spatial gradient and divergence.
We use the cylinder notation from the introduction.
The quantitative statements about vanishing order are expressed
through the $L^2$ norm of the time zero trace, as in \eqref{df}.

We begin with a result from \cite[Lemma 4]{EF}, which provides a weight function $\sigma$ with the convexity properties that are needed in the Carleman estimate in Proposition \ref{Prop_Carleman} below.

\begin{lemma}\label{sig}
		Consider $$\theta(t)=t^{1/2}\left( \operatorname{log}\frac{1}{t}\right)^{3/2}.$$
		For $\lambda >0$, let $\s$ be the solution of the ordinary differential equation
		\begin{align}\label{ode}
			\frac{d}{dt}\operatorname{log} \left(\frac{\s}{t\s'}\right)=\frac{\theta(\lambda t)}{t},\;\;\;\;\s(0)=0,\;\;\s'(0)=1,
		\end{align}
		Then there exists a universal constant $N>0$ such that, when $0\le \lambda t \le 1/2$, one has
		\begin{itemize}
			\item[(i)] $t/N \le \s(t) \le t.$
			\item[(ii)]  $1/N \le \s'(t) \le 1.$
		\end{itemize}
	\end{lemma}


The proof of the time-monotonicity estimate in Lemma~\ref{mon}
rests on a Hardy inequality for the fundamental solution of the
forward operator. We derive this inequality from a weighted
version of the classical gradient estimate of Li and Yau~\cite{LY}
adapted to time-dependent metrics.
\begin{prop}\label{LiYau}
Let $A$ be a symmetric, uniformly elliptic matrix field with
bounded $C^2$ norm on $\mathbb R^n\times[0,1]$. Let
$\mathcal G(x,t;y,0)$ be the fundamental solution of
$\partial_t-\operatorname{div}(A(x,t)\nabla)$. Then
\[
    \frac{\langle A\nabla_x\mathcal G,\nabla_x\mathcal G\rangle}
         {\mathcal G^2}
    -2\frac{\partial_t\mathcal G}{\mathcal G}
    \leq \frac{K}{t},
    \qquad 0<t\leq1,
\]
where $K$ depends only on the dimension, the ellipticity
constant, and the $C^2$ bound on $A$.
\end{prop}

\begin{proof}
Set $g(t)=A(\cdot,t)^{-1}$ and
$f(t)=\tfrac12\log\det g(t)$. Then
$e^{-f(t)}\,d\operatorname{vol}_{g(t)}=dx$, and the weighted
Laplacian is
\[
    \Delta_{f(t)}v
    =\Delta_{g(t)}v
     -\langle\nabla_{g(t)}f(t),\nabla_{g(t)}v\rangle_{g(t)}
    =\operatorname{div}(A(\cdot,t)\nabla v).
\]
Uniform ellipticity implies that $g(t)$ is complete. With
$m=n+1$, the $C^2$ bound on $A$ gives a uniform lower bound on
the $m$-dimensional Bakry--\'Emery Ricci tensor and uniform
bounds on $\partial_tg$, $\nabla_{g(t)}\partial_tg$,
$\nabla_{g(t)}f$, and $\nabla_{g(t)}\partial_tf$.

We apply the local weighted Li--Yau estimate
\cite[Theorem~2.6, estimate~(2.15)]{TV} with $\lambda=2$ and
with the zeroth-order and nonlinear terms set equal to zero.
At each point of evaluation we use a metric cylinder of fixed
radius. To stay away from the pole, we apply the estimate to
$u_\varepsilon(x,s)=\mathcal G(x,s+\varepsilon;y,0)$
with the shifted metric and weight $g(s+\varepsilon)$ and
$f(s+\varepsilon)$. The coefficient bounds are uniform in
$\varepsilon$. Evaluating at $s=t-\varepsilon$ and letting
$\varepsilon\downarrow0$ give
\[
    |\nabla_{g(t)}\log\mathcal G|_{g(t)}^2
    -2\partial_t\log\mathcal G
    \leq C(1+t^{-1}).
\]
The assertion follows from
$|\nabla_{g(t)}\log\mathcal G|_{g(t)}^2
=\langle A\nabla_x\mathcal G,\nabla_x\mathcal G\rangle/\mathcal G^2$
and $0<t\leq1$.
\end{proof}

The differential estimate in Proposition~\ref{LiYau} yields the
following Hardy inequality by spatial integration by parts.
In the proof of Lemma~\ref{mon}, we use this inequality to control
the potential term in the differential inequality for the squared
weighted $L^2$ norm.

\begin{lemma}\label{Hardy}
	Let $f$ be a compactly supported, differentiable function, and let $A$ be given as in Proposition \ref{LiYau}. For $0<t\le 1$, the following inequality holds:
	\begin{align*}
		\int_{\Rn \times \{t\}} f^2 \frac{\langle A \nabla \mathcal G, \nabla \mathcal G \rangle}{\mathcal G} dx \le  16 \int_{\Rn \times \{t\}} \langle {A}\nabla f, \nabla f \rangle \mathcal G dx +2K \int_{\Rn \times \{t\}} \frac{f^2}{t}\mathcal G dx,
	\end{align*}
	where $\mathcal G$ is the fundamental solution to $\partial_t-\operatorname{div}(A(x,t) \nabla)$.
\end{lemma}

\begin{proof}
	From the Li--Yau inequality in Proposition \ref{LiYau} we obtain
	\begin{align*}
		\int f^2 \frac{\langle A \nabla \mathcal G, \nabla \mathcal G \rangle}{\mathcal G} &\le 2\int f^2 {\mathcal G}_t +K \int \frac{f^2}{t}\mathcal G.
	\end{align*}
	Since $\mathcal G$ is the fundamental solution to $\partial_t-\operatorname{div}(A(x,t) \nabla)$, it satisfies ${\mathcal G}_t=\operatorname{div}(A(x,t) \nabla \mathcal G)$ for all $t>0$. An application of the divergence theorem thus allows us to rewrite the first integral in the right-hand side as follows
	\begin{align*}
		\int f^2 \frac{\langle A \nabla \mathcal G, \nabla \mathcal G \rangle}{\mathcal G} &\le 2\int f^2 \operatorname{div}(A(x,t) \nabla \mathcal G) +K \int \frac{f^2}{t}\mathcal G\\
		& = -2 \int \langle \nabla f^2, A(x,t) \nabla \mathcal G \rangle +K \int \frac{f^2}{t}\mathcal G.
	\end{align*}
	Next, we observe that, since $A$ is positive definite, its unique positive square root $\sqrt{A}$ is well-defined. Using $\sqrt{A}$ and Young's inequality, we find
	\begin{align*}
		\big|\langle \nabla f^2, A(x,t) \nabla \mathcal G \rangle \big| &= \big|2f \langle \sqrt{A}\nabla f, \sqrt{A}\nabla \mathcal G \rangle \frac{\sqrt \mathcal G}{\sqrt \mathcal G}\big| \le \frac{1}{4} f^2 \frac{|\sqrt{A}\nabla \mathcal G|^2}{\mathcal G} + 4 |\sqrt{A}\nabla f|^2 \mathcal G\\
		&=\frac{1}{4} f^2 \frac{\langle {A}\nabla \mathcal G, \nabla \mathcal G \rangle}{\mathcal G} + 4 \langle {A}\nabla f, \nabla f \rangle \mathcal G.
	\end{align*}
	Substituting this bound in the previous inequality, we obtain
	\begin{align*}
		\int f^2 \frac{\langle A \nabla \mathcal G, \nabla \mathcal G \rangle}{\mathcal G} \le \frac{1}{2} \int f^2 \frac{\langle {A}\nabla \mathcal G, \nabla \mathcal G \rangle}{\mathcal G} + 8 \int \langle {A}\nabla f, \nabla f \rangle \mathcal G +K \int \frac{f^2}{t}\mathcal G.
	\end{align*}
	 Finally, absorbing the first term in the right-hand side into the left-hand side, and multiplying the resulting inequality by $2$, we conclude
	\begin{align*}
		\int f^2 \frac{\langle A \nabla \mathcal G, \nabla \mathcal G \rangle}{\mathcal G} \le  16 \int \langle {A}\nabla f, \nabla f \rangle \mathcal G +2K \int \frac{f^2}{t}\mathcal G.
	\end{align*}
	This completes the proof of the lemma.
	\end{proof}
	We use the Carleman estimate of \cite[Lemma~3.1]{AB} with the
potential set equal to zero. See also \cite[Lemma~6]{EFV}.
Throughout, we write
$G(x,t)=t^{-n/2}e^{-|x|^2/(4t)}$ for $t>0$; the constant
$(4\pi)^{-n/2}$ is omitted.
	\begin{prop}\label{Prop_Carleman}
	Assume that $A(0,0)=I$. There exist universal constants
$N>0$ and $\delta\in(0,1)$ such that, for every $\alpha\geq N$,
the following inequality holds:			\begin{align}\label{carl}
				& \alpha^2 \int \sigma_a^{-2\alpha} w^2 G_a
  + \alpha \int \sigma_a^{1-2\alpha} |\nabla w|^2 G_a \\
			& \le N \int \s_a^{1-2\A}(\D(A \n w)+w_t)^2 G_a
\notag\\			
& +\s(a)^{-2\A}\left(-\frac{a}{N}\int |\n w (x,0)|^2G(x,a)dx + N \A \int w^2(x,0)G(x,a)dx\right)\notag\\
			& +N^{2\A}\A^{2\A}\underset{t \ge 0}{\operatorname{sup}}\int w^2 + |\n w|^2 dx.\notag		\end{align} for all $0<a\le \frac{1}{4\lambda}$ and $w \in C_{0}^{\infty}(B_4 \times [0,\frac{1}{2\lambda}))$, where $\lambda=\A/\delta^2,$ $G_a(x,t)=G(x,t+a)$ and $\s_a(t)=\s(t+a).$
	\end{prop}
	We will also need the following regularity estimate for solutions to \eqref{meq}.
	\begin{lemma}\label{enl}
		Let $u$ be a solution of \eqref{meq} with $V \in L^{p,q}$ with $p,q$ satisfying \eqref{pq}. Then there exists a universal constant $C_E$   such that
		\begin{align}\label{eniq}
			||u||_{L^{\infty}(Q_3)}+||\n u||_{L^{\infty}(Q_3)} \le C_E (1+\|V\|_{p,q})^{m}|| u||_{L^2(Q_4)}.
		\end{align}
Here $m=m(n,p,q)>0$.
	\end{lemma}

For later use, write
\[
    P_{p,q}(V):=(1+\|V\|_{p,q})^{2m}.
\]
This is the factor contributed by \eqref{eniq} to the squared
cutoff estimates. In the proof of Theorem~\ref{main}, it enters
the choice of the Carleman parameter through a logarithm.	

	Although Lemma \ref{enl} is classical, we were unable to find a precise reference, and for this reason we provide a self-contained proof in the Appendix, see Theorem \ref{grad_est} below. We next recall the parabolic version of the Sobolev embedding from \cite[Lemma 3]{AS}.
	\begin{prop}\label{Sobolev}
		Let $w \in L^{2,\infty}(Q_4)$ and $\nabla w \in L^{2,2}$. Assume that $w$ has compact support in the variable $x$. Then $w$ is in $L^{2p',2q'}$ for all pairs of exponents $(p',q')$ whose H\"older conjugates
		$(p, q)$ satisfy
		$$\frac{n}{2p}+\frac{1}{q} \le 1.$$
		Moreover, the following estimate holds $$\|w\|_{2p',2q'}^2 \le C_n(\|w\|_{2,\infty}^2+\|\nabla w\|^2_{2,2}), $$
		for some dimensional constant $C_n$.
	\end{prop}

	Finally, we recall the following result from \cite[Lemma 4]{EFV}. It will be used to obtain the quantitative space-like doubling property which leads to the vanishing order estimate in Theorem \ref{main}.

\begin{lemma}\label{do}
	Assume that $N \ge 1,$ $h \in C_{0}^{\infty}(\R^n)$ and the inequality \begin{align*}
		2a \int_{\Rn} |\n h|^2 e^{-|x|^2/4a}dx + \frac{n}{2}\int_{\Rn} h^2 e^{-|x|^2/4a}dx \le N  \int_{\Rn} h^2  e^{-|x|^2/4a}dx
	\end{align*}
	holds for $a \le \frac{1}{12N }.$ Then
	\begin{align}
		\int_{B_{2r}}h^2 dx \le e^N  \int_{B_{r}}h^2 dx
	\end{align}
	when $0 < r \le 1/2.$
\end{lemma}

	\vskip 0.2in

	\section{Local vanishing order estimates (Proof of Theorem \ref{main})}\label{s:1}
	
We first prove the weighted energy estimate needed to absorb the potential
in \eqref{carl}. We then show that the time-zero mass controls the mass on
a short interval of positive times. These estimates give a Gaussian
inequality on the time-zero trace, to which Lemma~\ref{do} applies.
The resulting doubling inequality implies \eqref{df}.

	\subsection{A weighted energy inequality}
	The weighted energy estimate below controls the supremum in time of
the squared weighted $L^2$ norm and the weighted space-time integral
of $|\nabla u|^2$. We use these bounds to estimate the potential term
in mixed norms.
	\begin{lemma}\label{lem:energy}
		Let $u(x,t)$ be a solution to $\partial_t u + \text{div}(A\nabla u) = Vu$ in $\Omega \times [0,T)$. Let $\psi(x)$ be a smooth spatial cutoff, $\phi(t)$ a smooth time cutoff supported in $[0,T)$, and $G_a(x,t)$ a Gaussian kernel satisfying $\partial_t G_a = \Delta G_a$ for $t > 0$. Then the following energy inequality holds:
		\begin{align}\label{en_sup}
			&\sup_s \int_{\Omega} u^2 \phi^2 \psi^2 \sigma_a^{1-2\alpha} G_a \, dx \bigg|_{s}
			+ \int_0^T \int_{\Omega} |\nabla u|^2 \phi^2 \psi^2 \sigma_a^{1-2\alpha} G_a \, dx \, dt \nonumber \\
			&\quad \le C\int_0^T \int_{\Omega} u^2 \phi^2 \psi^2 \sigma_a^{1-2\alpha} G_a \left[ \frac{|\partial_t \phi|}{\phi}
			+  \frac{\alpha \sigma_a'}{\sigma_a} + \frac{|\nabla \psi|^2}{ \psi^2}  + \frac{|\nabla \psi||\nabla G_a|}{\psi G_a}
			+ \frac{|A-I|^2|\nabla G_a|^2}{ G_a^2} + |V| \right] \, dx \, dt.
		\end{align}
	\end{lemma}

	\begin{proof}
		We alert the reader that in what follows we differentiate $u$ formally in $t$. This can be justified in a standard way, by replacing $u$ with its Steklov average in $t$ and then passing to the limit. Consider the test function $\eta = u \phi^2(t) \psi^2(x) G_a(x,t) \sigma_a^{1-2\alpha}$. Multiplying the equation $-\partial_t u - \text{div}(A \nabla u) =- Vu$ by $\eta$, and integrating over the spatial domain $\Omega$ and the time interval $[s, T)$, we obtain
		\begin{align}\label{eq:variational}
			&-\frac{1}{2} \int_s^T \int_{\Omega} \partial_t(u^2) \phi^2 \psi^2 \sigma_a^{1-2\alpha} G_a \, dx \, dt \nonumber \\
			&\quad + \int_s^T \int_{\Omega} \langle A\nabla u ,\nabla \left( u \phi^2 \psi^2 \sigma_a^{1-2\alpha} G_a \right) \rangle \, dx \, dt
			= -\int_s^T \int_{\Omega} V u^2 \phi^2 \psi^2 \sigma_a^{1-2\alpha} G_a \, dx \, dt.
		\end{align}
		Integrating by parts in $t$, and using the fact that $\phi(t)$ is a smooth cutoff vanishing at $T$, we can rewrite the first term in \eqref{eq:variational} as follows
		\begin{align}\label{eq:time_ibp}
			&-\frac{1}{2} \int_s^T \int_{\Omega} \partial_t(u^2) \phi^2 \psi^2 \sigma_a^{1-2\alpha} G_a \, dx \, dt
			= \frac{1}{2} \int_{\Omega} u^2 \phi^2 \psi^2 \sigma_a^{1-2\alpha} G_a \, dx \bigg|_{t=s} \nonumber \\
			&\quad + \int_s^T \int_{\Omega} u^2 \phi^2 \psi^2 \sigma_a^{1-2\alpha} G_a \left[ \frac{\partial_t \phi}{\phi}
			+ \sigma_a'\frac{1-2\alpha}{2\sigma_a} + \frac{1}{2}\frac{\partial_t G_a}{G_a} \right] \, dx \, dt.
		\end{align}

		Next, we expand by the product rule the term in \eqref{eq:variational} which contains the spatial gradient, obtaining
		\begin{align}\label{eq:space_ibp}
			&\int_{\Omega} \langle A\nabla u , \nabla \left( u \phi^2 \psi^2 \sigma_a^{1-2\alpha} G_a \right) \rangle\, dx
			= \int_{\Omega} \langle A\nabla u, \nabla u \rangle \phi^2 \psi^2 \sigma_a^{1-2\alpha} G_a \, dx \nonumber \\
			&\qquad + \int_{\Omega} 2 u \phi^2 \psi \langle \nabla u, A\nabla \psi \rangle \sigma_a^{1-2\alpha} G_a \, dx
			+ \int_{\Omega} u \phi^2 \psi^2 \sigma_a^{1-2\alpha} \langle A\nabla u, \nabla G_a \rangle \, dx.
		\end{align}
		In order to exploit the identity $\partial_t G_a = \Delta G_a$, we write $A = I + (A-I)$ in the last term in the right-hand side of the above formula. This gives
		\begin{align*}
			&\int_{\Omega} u \phi^2 \psi^2 \sigma_a^{1-2\alpha} \langle A\nabla u, \nabla G_a \rangle\, dx \nonumber \\
			&\quad = \int_{\Omega} u \phi^2 \psi^2 \sigma_a^{1-2\alpha} \langle \nabla u,  \nabla G_a \rangle \, dx
			+ \int_{\Omega} u \phi^2 \psi^2 \sigma_a^{1-2\alpha}  \langle (A-I)\nabla u,  \nabla G_a \rangle \, dx.
		\end{align*}
		A further integration by parts in the first term in the right-hand side gives
		\begin{align}\label{eq:G_ibp}
			&\int_{\Omega} \frac{1}{2} \langle \nabla(u^2), \nabla G_a \rangle \phi^2 \psi^2 \sigma_a^{1-2\alpha} \, dx  = -\frac{1}{2} \int_{\Omega} u^2 \phi^2 \sigma_a^{1-2\alpha} \operatorname{div}(\psi^2 \nabla G_a) \, dx \nonumber \\
			&\quad = -\frac{1}{2} \int_{\Omega} u^2 \phi^2 \psi^2 \sigma_a^{1-2\alpha} \Delta G_a \, dx
			- \int_{\Omega} u^2 \phi^2 \psi \sigma_a^{1-2\alpha} \langle \nabla \psi,  \nabla G_a \rangle  \, dx.
		\end{align}
		Substituting \eqref{eq:G_ibp} in \eqref{eq:space_ibp}, we find
		\begin{align}\label{eq:space_ibp1}
			&\int_{\Omega} \langle A\nabla u, \nabla \left( u \phi^2 \psi^2 \sigma_a^{1-2\alpha} G_a \right) \rangle \, dx \\
			&	= \int_{\Omega} \langle A\nabla u, \nabla u \rangle \phi^2 \psi^2 \sigma_a^{1-2\alpha} G_a \, dx  + \int_{\Omega} 2 u \phi^2 \psi \langle \nabla u , A\nabla \psi \rangle \sigma_a^{1-2\alpha} G_a \, dx \notag \\
			& -\frac{1}{2} \int_{\Omega} u^2 \phi^2 \psi^2 \sigma_a^{1-2\alpha} \Delta G_a \, dx
			- \int_{\Omega} u^2 \phi^2 \psi \sigma_a^{1-2\alpha} \langle \nabla \psi, \nabla G_a \rangle \, dx
			\notag
			\\
			& + \int_{\Omega} u \phi^2 \psi^2 \sigma_a^{1-2\alpha}  \langle (A-I)\nabla u,  \nabla G_a \rangle \, dx.\notag		\end{align}
		We now observe that, once we substitute $\Delta G_a = \partial_t G_a$, the term $-\frac{1}{2} \int_{\Omega} u^2 \phi^2 \psi^2 \sigma_a^{1-2\alpha} \partial_t G_a \, dx$ in \eqref{eq:space_ibp1} cancels the term containing $\frac{1}{2}\frac{\partial_t G_a}{G_a}$ in \eqref{eq:time_ibp}.

		For the remaining terms we use Young's inequality ($2ab \le \frac{1}{4\Lambda} a^2 + 4\Lambda b^2$), and find
		\begin{align}\label{eq:young}
			2 \left| u \phi^2 \psi \langle \nabla u, A\nabla \psi \rangle \sigma_a^{1-2\alpha} G_a \right|
			&\le \frac{1}{4\Lambda} |\nabla u|^2 \phi^2 \psi^2 \sigma_a^{1-2\alpha} G_a
			+ 4\Lambda \|A\|_{\infty}^2 u^2 \phi^2 |\nabla \psi|^2 \sigma_a^{1-2\alpha} G_a,
			\\
			\left| u \phi^2 \psi^2 \sigma_a^{1-2\alpha} \langle (A-I)\nabla u, \nabla G_a \rangle \right|
			&	\le \frac{1}{4\Lambda} |\nabla u|^2 \phi^2 \psi^2 \sigma_a^{1-2\alpha} G_a
			+ 4\Lambda u^2 \phi^2 \psi^2 \sigma_a^{1-2\alpha} |A-I|^2 \frac{|\nabla G_a|^2}{G_a}. \notag
		\end{align}

		We now use \eqref{eq:time_ibp}, \eqref{eq:space_ibp1} and \eqref{eq:young} in \eqref{eq:variational}, and we apply the ellipticity condition
\[
\langle A \nabla u, \nabla u \rangle \ge \Lambda^{-1} |\nabla u|^2.
\]
 Absorbing the gradient terms into the left-hand side, and collecting all the remaining terms which contain $u^2$ in the right-hand side, we obtain an inequality valid for every $s \in [0,T)$. Since $s$ is arbitrary, the desired energy inequality \eqref{en_sup} follows.
	\end{proof}
	\subsection{Quantitative monotonicity in time}

We next show that the $L^2$ norm of $u(\cdot,t)$ on $B_{2\rho}$
is bounded from below in terms of the $L^2$ norm of $u(\cdot,0)$
on $B_\rho$ for a short interval of positive times. The length of
this interval depends explicitly on the mixed norm of $V$ and on
the normalization quantity defined below. This extends the
bounded-potential estimate in \cite[Lemma~3.6]{AB}.

Let $u$ solve \eqref{meq} in $Q_4$ under the standing assumptions.
For $0<\rho\leq 1$ such that $u(\cdot,0)\not\equiv 0$ in $B_\rho$,
set
\begin{equation}\label{theta-rho}
    \Theta_\rho
    = \frac{\displaystyle\int_{Q_4}u^2(x,t)\,dX}
           {\displaystyle\rho^2\int_{B_\rho}u^2(x,0)\,dx}.
\end{equation}
In particular, $\Theta_1=\Theta$, with $\Theta$ defined in
\eqref{theta}. With
\[
    \kappa=\frac{1}{2-\frac np-\frac1q},
\]
we set
\begin{equation}\label{tsmall}
    T_{\rho,N}
    = \frac{\rho^2}
           {N\log (NP_{p,q}(V)\Theta_\rho\bigr)
            +N\bigl(\|V\|_{p,q}^{\kappa}+1\bigr)}.
\end{equation}

\begin{lemma}\label{mon}
There exists a universal constant $N>1$ such that, for $u$ and $\rho$
as above and every $0<t\leq T_{\rho,N}$,
\begin{equation}\label{moni}
    N e^{N\|V\|_{p,q}^{\kappa}}
    \int_{B_{2\rho}}u^2(x,t)\,dx
    \geq \int_{B_\rho}u^2(x,0)\,dx.
\end{equation}
\end{lemma}			
\begin{proof}
We alert the reader that the proof below requires differentiating $u$ in $t$. For this reason, we assume that $V$ is smooth, so that $u_t$ exists. The general case can then be obtained by approximating \eqref{meq} with smooth problems (i.e., by considering solutions $u^{\ve}$ to \eqref{meq} in $Q_4$ corresponding to mollified $V$ with boundary values $u$), by deriving \eqref{moni} for the solutions $u^{\ve}$ of the approximating problems, and then by passing to the limit.

We first prove \eqref{moni} when $\rho=1$, and then obtain the general case by rescaling. When $\rho=1$, the idea is to derive a differential inequality for the weighted average $H(t)$ defined below, in which the contribution of the potential is controlled by means of the Hardy inequality in Lemma \ref{Hardy}.

Let us consider the function $
 f(x,t)=u(x,t)\phi(x),
 $
 where $\phi\equiv 1$ in $B_{3/2}$ and $\phi\equiv 0$ outside $B_2$. We also extend the operator $\partial_t-\operatorname{div}(A\nabla)$ to the whole space $\mathbb{R}^{n+1}$ so that  the $C^{2}$ norm and the uniform ellipticity of $A$ are preserved. We then set

  $$ H(t)=\int_{\mathbb{R}^n} f^2(x,t)\mathcal{G}(x,t;y,0)dx,$$
 where $\mathcal{G}(x,t;y,s)$ denotes the fundamental solution in $\mathbb{R}^{n+1}$ associated with the forward heat-type operator $\partial_t-\operatorname{div}(A\nabla)$, satisfying
 $\mathcal{G}_t-\operatorname{div}(A\nabla\mathcal{G})=\delta_{(y,s)}.
 $
 We recall that the fundamental solution $\mathcal{G}$ has the following well-known properties
	\begin{equation}
		\begin{cases}
			\int_{\R^n} \mathcal{G}(x,t;y, 0) dy = 1,\\
			\int_{\R^n} \mathcal{G}(x,t;y,0) \phi(y) dy \to \phi(x) \quad \text{as } t \to 0^+.
		\end{cases}
	\end{equation}
	For a detailed treatment, see for instance \cite[Chapter 1]{Fr}. Differentiating $H(t)$ with respect to $t>0$, we obtain
	\begin{align*}
		H'(t) &= \int 2ff_t \mathcal{G} + \int f^2 \mathcal{G}_t \\
		&= \int 2ff_t \mathcal{G} + \int f^2 \D(A \n \mathcal{G})\\
		&= \int 2ff_t \mathcal{G} - \int \langle A \n f^2, \n \mathcal{G} \rangle \\
		&= \int 2ff_t \mathcal{G} + \int \D(A \n f^2)\mathcal{G}\\
		&= 2\int f(f_t + \D(A \n f))\mathcal{G} + 2\int \langle A \n f, \n f \rangle \mathcal{G}.
	\end{align*}
	Using $f_t = u_t \phi$,
	$$ \D(A\n f ) = \phi \D(A \n u) + 2 \langle A \n u, \n \phi \rangle + u \D(A \n \phi),$$
	and \eqref{meq}, it follows that $$f_t + \D(A \n f) = Vf + u\D(A \n \phi) + 2 \langle A\n u, \n \phi \rangle.$$ Substituting in the above formula for $H'(t)$, we find
	\begin{align}\label{dH}
		H'(t) = 2\int Vf^2\mathcal{G} + 2\int f\big(u\D(A \n \phi) + 2 \langle A \n u, \n \phi \rangle\big) \mathcal{G} +2 \int \langle A \n f, \n f \rangle \mathcal{G}.
	\end{align}
	We now estimate the first term in the right-hand side of \eqref{dH}, which contains the potential $V$. H\"older's inequality with exponents $p$ and $\frac{p}{p-1}$, followed by the interpolation inequality between the exponents $2$ and $\frac{2n}{n-2}$, gives
	\begin{align*}
		\left|\int Vf^2\mathcal{G}\right| &\le \|V(\cdot, t)\|_{L^p} \left(\int (f \sqrt{\mathcal{G}})^{2p/(p-1)}dx \right)^{(p-1)/p}\\
		&\le \|V(\cdot, t)\|_{L^p} \left(\int f^2\mathcal{G} dx \right)^{\theta_1} \left(\int (f \sqrt{\mathcal{G}})^{2n/(n-2)} dx \right)^{\frac{n-2}{2n}(1-\theta_1)\cdot 2},
	\end{align*}
	where $\theta_1$ is determined by the relation
	$$\frac{p-1}{2p} = \frac{\theta_1}{2} + \frac{(1-\theta_1)(n-2)}{2n}.$$  From such a relation, it follows that \begin{equation}\label{th1}\theta_1=1-\frac{n}{2p}.\end{equation}
	We emphasise that \eqref{pq} implies $p>n$, and therefore
	\[
	\frac{2p}{p-1} < \frac{2n}{n-1} < \frac{2n}{n-2},\]
	This guarantees that the above interpolation is legitimate. 

	Since $\frac{2n}{n-2}$ is the critical Sobolev exponent and $f$ is compactly supported in $B_2$, the Sobolev inequality gives
	\begin{align*}
		\left|\int Vf^2\mathcal{G} \right|
		&\le C\|V(\cdot, t)\|_{L^p}\left(\int f^2\mathcal{G} \right)^{\theta_1} \left(\int |\n (f \sqrt{\mathcal{G}})|^2 \right)^{(1-\theta_1)}\\
		&\le C\|V(\cdot, t)\|_{L^p}\left(\int f^2\mathcal{G} \right)^{\theta_1} \left(\int \big(|\n f|^2 + \frac{|\nabla \mathcal{G}|^2}{4\mathcal{G}^2}f^2\big) \mathcal{G} \right)^{(1-\theta_1)}\\
		&\le C\|V(\cdot, t)\|_{L^p}\left(\int f^2\mathcal{G} \right)^{\theta_1} \left(\int \big(\langle A\n f,\n f \rangle + \frac{\langle A \nabla \mathcal{G}, \n \mathcal{G} \rangle}{4\mathcal{G}^2}f^2\big) \mathcal{G} \right)^{(1-\theta_1)},
	\end{align*}
	where in the last inequality we have used the uniform ellipticity of $A$. Next, we use Lemma \ref{Hardy} to bound the term $\int  \frac{\langle A \nabla \mathcal{G}, \n \mathcal{G} \rangle}{4\mathcal{G}}f^2$  and obtain
	\begin{align*}
	\left|	\int Vf^2\mathcal{G} \right|
		&\le C\|V(\cdot, t)\|_{L^p}\left(\int f^2\mathcal{G} \right)^{\theta_1} \left(\int \big(\langle A\n f,\n f \rangle + K \frac{f^2}{t}\big) \mathcal{G} \right)^{(1-\theta_1)}.
	\end{align*}
	Applying the elementary inequality $(A+B)^{1-\theta_1} \le A^{1-\theta_1} + B^{1-\theta_1}$, we arrive at
	\begin{align*}
			\left|	\int Vf^2\mathcal{G} \right|
		&\le  \left((C\|V(\cdot, t)\|_{L^p})^{1/\theta_1}\int f^2\mathcal{G} \right)^{\theta_1}\left(\int \langle A\n f,\n f \rangle \mathcal{G} \right)^{1-\theta_1}\\
		&\ \  +C\|V(\cdot, t)\|_{L^p} \left(\int f^2\mathcal{G} \right)^{\theta_1}\left( \int K \frac{f^2}{t} \mathcal{G} \right)^{(1-\theta_1)}.
	\end{align*}
	Applying Young's inequality with exponents $1/\theta_1$ and $1/(1-\theta_1)$ to the first term, we find
	\begin{align*}
			\left|	\int Vf^2\mathcal{G} \right|
		&\le N  \big(\theta_1\|V(\cdot, t)\|_{L^p}^{1/\theta_1} + \|V(\cdot, t)\|_{L^p}|t|^{-1+\theta_1}\big)\int f^2\mathcal{G} + (1-\theta_1) \int \langle A\n f, \n f \rangle \mathcal{G}.
	\end{align*}
	Consequently, for $t<1$ we obtain from \eqref{dH} the following differential inequality
	\begin{align*}
		H'(t) &\ge -N \big(\|V(\cdot, t)\|_{L^p}^{1/\theta_1} + \|V(\cdot, t)\|_{L^p}|t|^{-1+\theta_1}\big) H(t) - 2N\int |f|(|u|+|\n u|)\chi_{B_2\setminus B_{3/2}}\mathcal{G} +2\theta_1 \int \langle A\n f, \n f \rangle \mathcal{G} \\
		&\ge -N \big(\|V(\cdot, t)\|_{L^p}^{1/\theta_1} + \|V(\cdot, t)\|_{L^p}|t|^{-1+\theta_1}\big) H(t) - 2N\int |f|(|u|+|\n u|)\chi_{B_2\setminus B_{3/2}}\mathcal{G}.
	\end{align*}
	 Arguing as in \cite{EFV}, by the bounds for $\mathcal{G}$ the error term due to the cut-off can be controlled as follows
	\[
	|2N\int |f|(|u|+|\n u|)\chi_{B_2\setminus B_{3/2}}\mathcal{G}| \leq \frac{N_1}{t^{n/2}}e^{-\frac{1}{4N_1t}}\int (|u|^2+|\n u|^2).
	\]
	 We thus obtain, for a new $N$,
	\begin{align*}
		H'(t) \ge -N \big(\|V(\cdot, t)\|_{L^p}^{1/\theta_1} + \|V(\cdot, t)\|_{L^p}|t|^{-1+\theta_1}\big) H(t) - \frac{N}{t^{n/2}}e^{-\frac{1}{4Nt}}\int (|u|^2+|\n u|^2).
	\end{align*}
	Using the regularity estimate \eqref{eniq} to bound the cutoff
error, we obtain
\begin{align*}
    H'(t)
    &\geq -N\Bigl(
        \|V(\cdot,t)\|_{L^p}^{1/\theta_1}
        +t^{-1+\theta_1}\|V(\cdot,t)\|_{L^p}
        \Bigr)H(t)\\
    &\quad
        -N P_{p,q}(V)t^{-n/2}e^{-1/(4Nt)}
         \int_{Q_4}u^2\,dX.
\end{align*}
	 Since for sufficiently small $t$ one has $t^{-n/2}e^{-\frac{1}{4Nt}} \le e^{-\frac{1}{8Nt}}$, by choosing $N$ sufficiently large we deduce
	\begin{align*}
		H'(t) \ge -N \big(\|V(\cdot, t)\|_{L^p}^{1/\theta_1} + \|V(\cdot, t)\|_{L^p}|t|^{-1+\theta_1}\big) H(t) - P_{p,q}(V)Ne^{-\frac{1}{Nt}}\int_{Q_4} u^2.
	\end{align*}
With the aid of an integrating factor, the latter differential inequality can be rewritten as
	\begin{align}\label{derH}
		&\frac{d}{dt} \left[ \exp\left( N\int_0^t (\|V(\cdot, s)\|_{L^p}^{1/\theta_1} + \|V(\cdot, s)\|_{L^p}|s|^{-1+\theta_1}) ds \right) H(t) \right] \\
		&\ge -\exp\left( N\int_0^t (\|V(\cdot, s)\|_{L^p}^{1/\theta_1} + \|V(\cdot, s)\|_{L^p}|s|^{-1+\theta_1}) ds \right)P_{p,q}(V)Ne^{-\frac{1}{Nt}}\int_{Q_4} u^2. \notag
	\end{align}
	We next estimate the integrals appearing in \eqref{derH}. For the first one, H\"older's inequality with exponents $\theta_1 q$ and $\frac{\theta_1 q}{\theta_1 q-1}$ (note that $\theta_1 q = q - \frac{nq}{2p} > 1$ since $\frac{n}{2p}+\frac{1}{q}<1$) gives
	\begin{align}\label{l1}
		\int_0^t \|V(\cdot, s)\|_{L^p}^{1/\theta_1} ds \le \left(\int_0^t \|V(\cdot, s)\|_{L^p}^{q} ds \right)^{1/(\theta_1 q)} t^{\frac{\theta_1 q-1}{\theta_1 q}} = \|V\|_{p,q}^{1/\theta_1}t^{\frac{\theta_1 q-1}{\theta_1 q}}.
	\end{align}
	Similarly, for the second one, H\"older's inequality with exponents $q$ and $\frac{q}{q-1}$ gives
	\begin{align}\label{l2}
		\int_0^t \|V(\cdot, s)\|_{L^p}|s|^{-1+\theta_1} ds &\le \left( \int_0^t \|V(\cdot, s)\|_{L^p}^q ds \right)^{1/q} \left(\int_0^t s^{\frac{(-1+\theta_1)q}{q-1}} ds \right)^{(q-1)/q} \\
		&\le N \|V\|_{p,q} t^{-1+\theta_1 +\frac{q-1}{q}} = N \|V\|_{p,q} t^{\frac{\theta_1 q-1}{q}}.
	\end{align}

When $q=\infty$, the estimates \eqref{l1}--\eqref{l2} are
replaced by their essential-supremum counterparts. Indeed, writing
$M=\|V\|_{p,\infty}$, we have
\[
 \int_0^t\|V(\cdot,s)\|_{L^p}^{1/\theta_1}\,ds
 \leq M^{1/\theta_1}t,
 \qquad
 \int_0^t s^{-1+\theta_1}\|V(\cdot,s)\|_{L^p}\,ds
 \leq \frac{M}{\theta_1}t^{\theta_1}.
\]
Thus the subsequent argument applies with
$\kappa=1/(2\theta_1)=1/(2-n/p)$. The expressions involving $q$
in that argument are understood as their limits when $q=\infty$.

	We now integrate \eqref{derH} over the interval $(0,t)$. Using \eqref{l1}, \eqref{l2}, and the fact that $\lim_{t \to 0^+} H(t) = u^2(y,0)$ for $y \in B_1$, we obtain
	\begin{align}\label{intp}
		&\exp\left( N \|V\|_{p,q}^{1/\theta_1}t^{\frac{\theta_1 q-1}{\theta_1 q}} + N \|V\|_{p,q} t^{\frac{\theta_1 q-1}{q}} \right) \int f^2(x,t) \mathcal{G}(x,t;y,0) dx \\
		&\ge u^2(y,0) - \exp\left( N \|V\|_{p,q}^{1/\theta_1}t^{\frac{\theta_1 q-1}{\theta_1 q}} + N \|V\|_{p,q} t^{\frac{\theta_1 q-1}{q}} \right) P_{p,q}(V)Nte^{-\frac{1}{Nt}}\int_{Q_4} u^2 dX. \notag
	\end{align}
	We next integrate this inequality with respect to the variable $y$ over $B_1$. Interchanging the order of integration, and using  $\int_{\Rn}  \mathcal{G}(x,t;y,0) dy = 1$, we deduce
	\begin{align}\label{monp}
		&\exp\left( N \|V\|_{p,q}^{1/\theta_1}t^{\frac{\theta_1 q-1}{\theta_1 q}} +N \|V\|_{p,q} t^{\frac{\theta_1 q-1}{q}} \right) \int_{B_2} u^2(x,t) dx  \\
		&\ge \exp\left( N \|V\|_{p,q}^{1/\theta_1}t^{\frac{\theta_1 q-1}{\theta_1 q}} +N \|V\|_{p,q} t^{\frac{\theta_1 q-1}{q}} \right) \int_{B_2} f^2(x,t) dx \notag \\
		&\ge \int_{B_1}u^2(x,0) dx - \exp\left( N \|V\|_{p,q}^{1/\theta_1}t^{\frac{\theta_1 q-1}{\theta_1 q}} + N\|V\|_{p,q} t^{\frac{\theta_1 q-1}{q}} \right) P_{p,q}(V)Nte^{-\frac{1}{Nt}}\int_{Q_4} u^2 dX. \notag
	\end{align}
	By \eqref{eniq},
\[
    \int_{B_1}u^2(x,0)\,dx
    \leq C_0 P_{p,q}(V)\int_{Q_4}u^2\,dX,
    \qquad C_0=|B_1|C_E^2.
\]
Thus $C_0P_{p,q}(V)\Theta\geq 1$. Increasing $N$ if necessary,
independently of $\|V\|_{p,q}$, we obtain
\[
    N\log\!\bigl(2N P_{p,q}(V)\Theta\bigr)
    \geq N\log(2N/C_0)>1.
\]
Set
\begin{equation}\label{cho1}
    \kappa=\begin{cases}
    \dfrac{q}{2\theta_1q-1},&q<\infty,\\[4pt]
    \dfrac{1}{2\theta_1},&q=\infty.
    \end{cases}
\end{equation}
Then, for
\begin{equation}\label{res}
    0<t\leq
    \frac{1}
         {2N\log\!\bigl(2N P_{p,q}(V)\Theta\bigr)
          +(4N^2)^\kappa\bigl(\|V\|_{p,q}^{\kappa}+1\bigr)},
\end{equation}
we have
\begin{align}\label{mon2}
    &\exp\!\left(
        N\|V\|_{p,q}^{1/\theta_1}t^{\frac{\theta_1q-1}{\theta_1q}}
        +N\|V\|_{p,q}t^{\frac{\theta_1q-1}{q}}
      \right)
      NP_{p,q}(V)e^{-1/(Nt)}\int_{Q_4}u^2\,dX \\
    &\qquad\leq \frac12\int_{B_1}u^2(x,0)\,dx. \notag
\end{align}

To verify \eqref{mon2}, note that \eqref{res} gives
\begin{equation}\label{tv1}
    \|V\|_{p,q}\leq (4N^2)^{-1}t^{-1/\kappa}.
\end{equation}
Using \eqref{cho1} and \eqref{tv1}, we obtain
\begin{equation}\label{lb1}
    N\|V\|_{p,q}^{1/\theta_1}t^{\frac{\theta_1q-1}{\theta_1q}}
    \leq \frac{1}{4Nt}.
\end{equation}
Similarly, since $t<1$ and $\theta_1\leq 1$, we have
\begin{equation}\label{lb2}
    N\|V\|_{p,q}t^{\frac{\theta_1q-1}{q}}
    \leq \frac{1}{4Nt^{\theta_1}}
    \leq \frac{1}{4Nt}.
\end{equation}
It follows from \eqref{lb1} and \eqref{lb2} that the left-hand
side of \eqref{mon2} is bounded above by
\begin{equation}\label{lb4}
    NP_{p,q}(V)e^{-1/(2Nt)}\int_{Q_4}u^2\,dX.
\end{equation}
By \eqref{res},
\[
    t\leq \frac{1}{2N\log\!\bigl(2N P_{p,q}(V)\Theta\bigr)}.
\]
Consequently, the expression in \eqref{lb4} is at most
\[
    \frac{1}{2\Theta}\int_{Q_4}u^2\,dX
    =\frac12\int_{B_1}u^2(x,0)\,dx.
\]
This proves \eqref{mon2}.

Substituting \eqref{mon2} into \eqref{monp} and using
\eqref{tv1}, we obtain
\[
    N\exp\!\left(
        N\bigl(\|V\|_{p,q}^{\kappa}
               +\|V\|_{p,q}^{\theta_1\kappa}\bigr)
      \right)
    \int_{B_2}u^2(x,t)\,dx
    \geq \int_{B_1}u^2(x,0)\,dx.
\]
Since $\|V\|_{p,q}^{\theta_1\kappa}\leq
1+\|V\|_{p,q}^{\kappa}$, we may enlarge $N$ to obtain
\begin{equation}\label{scale1}
    N e^{N\|V\|_{p,q}^{\kappa}}
    \int_{B_2}u^2(x,t)\,dx
    \geq \int_{B_1}u^2(x,0)\,dx
\end{equation}
for $t$ satisfying \eqref{res}. Since $\theta_1=1-\frac{n}{2p}$,
we have
\[
    \kappa=\frac{q}{2\theta_1q-1}
           =\frac{1}{2-n/p-1/q}.
\]

This proves the lemma when $\rho=1$. For $0<\rho\leq1$, set
$\widetilde u(x,t)=u(\rho x,\rho^2t)$. Then
\[
    \operatorname{div}(\widetilde A\nabla\widetilde u)
    +\widetilde u_t
    =\widetilde V\widetilde u,
\]
where $\widetilde A(x,t)=A(\rho x,\rho^2t)$ and
$\widetilde V(x,t)=\rho^2V(\rho x,\rho^2t)$. By a change of
variables,
\[
    \|\widetilde V\|_{L^{p,q}(Q_4)}
    =\rho^{2-n/p-2/q}\|V\|_{L^{p,q}(Q_{4\rho})}
    \leq \|V\|_{p,q}.
\]
In particular, $P_{p,q}(\widetilde V)\leq P_{p,q}(V)$.
The normalization for $\widetilde u$ satisfies
\[
    \widetilde\Theta_\rho
    =\frac{\displaystyle\int_{Q_4}\widetilde u^2\,dX}
           {\displaystyle\int_{B_1}\widetilde u^2(x,0)\,dx}
    =\frac{\displaystyle\int_{Q_{4\rho}}u^2\,dX}
           {\displaystyle\rho^2\int_{B_\rho}u^2(x,0)\,dx}
    \leq\Theta_\rho.
\]
Applying \eqref{scale1} to $\widetilde u$ and changing variables
in the spatial integrals gives
\begin{equation}\label{tr1}
    N e^{N\|V\|_{p,q}^{\kappa}}
    \int_{B_{2\rho}}u^2(x,\rho^2t)\,dx
    \geq \int_{B_\rho}u^2(x,0)\,dx
\end{equation}
for
\begin{equation}\label{cht1}
    0<t\leq
    \frac{1}
         {2N\log\!\bigl(2N P_{p,q}(V)\Theta_\rho\bigr)
          +(4N^2)^\kappa\bigl(\|V\|_{p,q}^{\kappa}+1\bigr)}.
\end{equation}
Taking $\rho^2t$ as the new time variable and enlarging the
universal constant gives the conclusion of the lemma.

		\end{proof}
		
		The proof of Lemma~\ref{mon} also gives the following estimate,
which we use in Step~1 of the proof of Theorem~\ref{main}.

\begin{rmrk}\label{crmon}
Under the assumptions of Lemma~\ref{mon}, set
\[
    q_*=\frac{2}{1-\frac np},
    \qquad
    \kappa_*=\frac{1}{2-\frac np-\frac1{q_*}}
             =\frac{2}{3-\frac np}.
\]
Then, for a universal constant $N>1$,
\[
    N e^{N\|V\|_{p,q_*}^{\kappa_*}}
    \int_{B_{2\rho}}u^2(x,t)\,dx
    \geq \int_{B_\rho}u^2(x,0)\,dx
\]
whenever
\begin{equation}\label{tsmall2}
    0<t\leq
    \frac{\rho^2}
         {N\log\!\bigl(NP_{p,q}(V)\Theta_\rho\bigr)
          +N\bigl(\|V\|_{p,q_*}^{\kappa_*}+1\bigr)},
\end{equation}
where $\Theta_\rho$ is given by \eqref{theta-rho}. The norm
$\|V\|_{p,q}$ remains in the logarithmic term because the
interior regularity estimate \eqref{eniq} used in the proof
requires the standing condition \eqref{pq}, which is equivalent
to $q>q_*$.
\end{rmrk}

\subsection{Proof of Theorem \ref{main}}
The dependence of the Carleman parameter $\alpha$ on $V$ is
determined by the need to absorb the potential term in \eqref{carl}.
We first estimate this term separately in terms of the
$L^{p,q_*}$ and $L^{p,\infty}$ norms of $V$, where $q_*$ is given in
Remark~\ref{crmon}. For a general admissible pair $(p,q)$, we combine
the two estimates by decomposing $V$ according to the size of
$\|V(\cdot,t)\|_{L^p}$.

	\begin{proof} 
	By a standard linear change of spatial variables, we may
assume that $A(0,0)=I$. The changes in the radii and the
mixed norms are controlled by the ellipticity constant. 


    We divide the proof into three steps. In Step~1 we estimate the
potential term using the $L^{p,q_*}$ norm and derive the resulting
doubling inequality. In Step~2 we obtain the corresponding
$L^{p,\infty}$ estimate. In Step~3 we decompose the potential
according to the size of $\|V(\cdot,t)\|_{L^p}$ and combine the
two estimates. Throughout, the standing $L^{p,q}$ assumption is
used in the regularity estimate \eqref{eniq}.

We use the convention $1/\infty=0$. In particular, when
$p=\infty$,
\[
 q_*=\frac{2}{1-n/p}=2,
 \qquad \beta=\frac{2}{3-2n/p}=\frac23.
\]
Expressions below containing ratios of polynomials in $p$ are
understood by their finite limits, and the spatial H\"older
estimates are read as $L^\infty$ estimates. In Step~1, for example,
\[
 \int\sigma_a^{1-2\alpha}V^2w^2G_a
 \leq\|V\|_{\infty,2}^{,2}
      \sup_t\int\sigma_a^{1-2\alpha}w^2G_a\,dx.
\]
In Step~2, if $M=\|V\|_{\infty,\infty}$, the support of the time
cutoff and $\sigma_a(t)\leq t+a$ give
\[
 \int\sigma_a^{1-2\alpha}V^2w^2G_a
 \leq\frac{CM^2}{\alpha}
       \int\sigma_a^{-2\alpha}w^2G_a.
\]
This term is absorbed by the $\alpha^2$ term in \eqref{carl}
when $\alpha\geq C(1+M^{2/3})$. In Lemma~\ref{mon}, the case
$p=\infty$ is treated directly using
\[
 \left|\int Vf^2\mathcal G\right|
 \leq\|V(\cdot,t)\|_{L^\infty}\int f^2\mathcal G.
\]

\vskip 0.2in
\noindent \textbf{Step 1. The $L^{p,\,2p/(p-n)}$ estimate and the doubling argument.}

We show that there exists a universal constant $N$ such that for all $r \le 1/2$,  one has
		\begin{align}\label{df11}
			\int_{B_r} u^2(x,0)dx \geq   r^{\mathcal{C}} \int_{B_1} u^2(x,0)dx,
		\end{align}
		where $\mathcal{C}= N\operatorname{log}(NP_{p,q}(V)\Theta_\rho)+N(||V||_{p,q_*}^{2}+1)$, and $\Theta_\rho$ is given by \eqref{theta-rho}.

		  By standard arguments in real analysis, it suffices to show that the following quantitative doubling inequality holds for all $r<1/2$,
		\begin{align}
			\int_{B_{2r}} u^2(x,0)dx \le M \int_{B_r} u^2(x,0)dx,
		\end{align}
		where $M=\exp(N^4 \operatorname{log}(2NP_{p,q}(V)\Theta_{\rho})+N^4(\|V\|_{p,q_*}^{2}+1))$ and $\Theta_{\rho}$ is as in Lemma \ref{mon}. \\

		 We now prove the doubling inequality. Recall that $\lambda=\frac{\alpha}{\delta^2}$, and let $w(x,t)=u(x,t)\psi(x) \phi(t),$ where $\psi$ is a smooth spatial cutoff with $\psi \equiv 1$ in $B_2$,  $\psi =0$ outside $B_{3}$ and $|\nabla \psi| \lesssim 1$, whereas $\phi$ is a smooth cutoff in time with $\phi \equiv 1$ in $0\le t \le 1/8\lambda$, $\phi =0$ for $t \ge 1/4\lambda$ and $|\partial_t \phi| \lesssim \lambda$. From \eqref{meq} one easily verifies that $w$ solves
		$$ w_t + \D(A \nabla w) = Vw+ u \psi \phi_t+ \D(A \nabla \psi) u \phi + 2 \langle A \n \psi, \nabla u \rangle \phi .$$
	This gives
		\begin{align}\label{1st}
			(\D(A \n w)+ w_t)^2 \le 4V^2w^2+ C (u^2 +|\n u|^2)\chi_{B_3\setminus B_{2}}(x) +C\lambda^2u^2 \chi_{(0,1/4\lambda)\setminus (0,1/8\lambda)}(t).
		\end{align}
Applying the Carleman estimate \eqref{carl} to $w$ and using
\eqref{1st}, we obtain, after increasing $N$,
\begin{align}\label{est2}
			&\alpha^2 \int \sigma_a^{-2\A}w^2G_a +\alpha\int \sigma_a^{1-2\A}|\nabla w|^2G_a \le N\int \sigma_a^{1-2\alpha} V^2w^2 G_a+N^{2\A}\A^{2\A}\underset{t \ge 0}{\operatorname{sup}}\int w^2
			+|\n w|^2 dx\\
			&+ N \int \s_a^{1-2\A}(u^2 +|\n u|^2)\chi_{B_3\setminus B_{2}}(x) G_a +N \lambda^2\int \s_a^{1-2\A}u^2 \chi_{(0,1/4\lambda)\setminus (0,1/8\lambda)}(t)G_a\notag\\
			&
			+\s(a)^{-2\A}\left(-\frac{a}{N}\int |\n w (x,0)|^2G(x,a)dx + N \A \int w^2(x,0)G(x,a)dx\right).\notag
		\end{align}

	We first estimate the potential term in \eqref{est2}. The
resulting lower bound on the Carleman parameter $\alpha$ determines
the dependence of the vanishing order on the norms of $V$. Applying
H\"older's inequality in $x$ with exponents $p/2$ and $p/(p-2)$, we obtain
	\begin{align*}\int\int \sigma_a^{1-2\alpha} V^2w^2 G_a dxdt \le \int \left( \int |V|^p dx\right)^{2/p} \left(\int (\sigma_a^{1-2\alpha} w^2 G_a)^{p/(p-2)} dx\right)^{{(p-2)}/{p}}dt.\end{align*}
	 A further application of H\"older's inequality, this time in $t$ with exponents $p/(p-n)$ and $p/n$, gives
	\begin{align}\label{Vbdd}
		\int\int \sigma_a^{1-2\alpha} V^2w^2 G_a dxdt &\le \left(\int \left( \int |V|^p dx\right)^{\frac{2}{p}\cdot \frac{p}{p-n}}dt\right)^{\frac{p-n}{p}} \left(\int\left(\int (\sigma_a^{1-2\alpha} w^2 G_a)^{\frac{p}{p-2}}dx\right)^{\frac{p-2}{p}\cdot \frac{p}{n}}dt \right)^{\frac{n}{p}} \notag\\
		&=\|V\|_{p,{q_*}}^2 \|\sigma_a^{1/2-\alpha} w \sqrt{G_a}\|_{{\frac{2p}{p-2}},{\frac{2p}{n}} }^2.\end{align}
	Observe that
	$$\frac{n}{2(p/2)}+\frac{1}{p/(p-n)}=1$$
	and that the H\"older conjugates of $p/2$ and $p/(p-n)$ are $p/(p-2)$ and $p/n$, respectively. We can thus apply Proposition \ref{Sobolev}, obtaining
	\begin{align}\label{Sob}
		\|\sigma_a^{1/2-\alpha} w \sqrt{G_a}\|_{{\frac{2p}{p-2}},{\frac{2p}{n}} }^2
		&\le N\left(\sup_t \int \sigma_a^{1-2\alpha}w^2 G_a (\cdot, t) dx + \int \sigma_a^{1-2\alpha}|\nabla(w \sqrt{G_a})|^2 dx dt\right) \notag \\
		& \le  N\left(\sup_t \int \sigma_a^{1-2\alpha}w^2 G_a (\cdot, t) dx +\int \sigma_a^{1-2\alpha}w^2\frac{|\n G_a|^2}{4G_a} dx dt+ \int \sigma_a^{1-2\alpha}|\nabla w|^2 {G_a} dx dt\right).
		\end{align}
	 Using the energy inequality \eqref{en_sup}, along with $2\frac{|\nabla \psi||\n G_a|}{\psi G_a} \le \frac{|\nabla \psi|^2}{\psi^2 }+\frac{|\n G_a|^2}{ G_a^2}$ and $|A-I|^2 \lesssim 1$, we find
	\begin{align}\label{enbdd}
		&\sup_t \int_{B_4} \sigma_a^{1-2\alpha}w^2  G_a (\cdot, t) + \int \sigma_a^{1-2\alpha} w^2 \frac{|\nabla G_a|^2}{4G_a} \\
		&\ \ \ \ \ \ \le  N	\int w^2 \sigma_a^{1-2\alpha} G_a \left[ \frac{|\partial_t \phi|}{\phi} +  \frac{\alpha \sigma_a'}{\sigma_a} + \frac{|\n \psi |^2}{\psi^2} + \frac{| \n G_a |^2 }{ G_a^2} + |V| \right].\notag
	\end{align}
We now apply Lemma \ref{Hardy} with $A=I$ (in which case $K=n$) at time $t+a$ to $f=w(\cdot,t)$. Multiplying the resulting inequality by $\sigma_a^{1-2\alpha}(t)$, and integrating in $t$, we obtain
\begin{align}\label{gauss}
	\int w^2 \sigma_a^{1-2\alpha} \frac{| \n G_a |^2 }{ G_a} \le N \int \sigma_a^{1-2\alpha} |\n w|^2 G_a + N \int \sigma_a^{1-2\alpha} \frac{w^2}{t+a}G_a \notag \\
	\le N \int \sigma_a^{1-2\alpha} |\n w|^2 G_a + N \int \sigma_a^{-2\alpha} w^2G_a.
\end{align}
Here we have used $\s_a \sim t+a$.

By our choice of $\phi$ and $\psi$, we have $|\partial_t \phi| \lesssim \lambda$, $\text{supp}(\partial_t \phi) \subset [1/8\lambda,1/4\lambda]$ and $|\nabla \psi| \lesssim 1$, $\text{supp} (\nabla \psi) \subset B_3 \setminus B_2$. Consequently, we find
\begin{align}\label{suppen}
	&	\int w^2 \sigma_a^{1-2\alpha} G_a \left[ \frac{|\partial_t \phi|}{\phi} + \frac{|\n \psi |^2}{\psi^2} \right] \\
	&\le N \int u^2 \s_a^{1-2\alpha}\chi_{B_3 \setminus B_2}G_a +N \lambda \int \s_a^{1-2\A}u^2 \chi_{(0,1/4\lambda)\setminus (0,1/8\lambda)}(t)G_a. \notag
\end{align}
We next estimate the last term in the right-hand side of \eqref{enbdd}. By the Cauchy--Schwarz inequality, we find
\begin{align}\label{csp}
	\int  \sigma_a^{1-2\alpha} w^2|V| G_a &\le \frac{\lambda}{2} \int w^2 \sigma_a^{1-2\alpha} G_a + \frac{ 1 }{2\lambda} \int \sigma_a^{1-2\alpha} V^2 w^2 G_a \notag\\
	& \le \frac{1}{2 } \int w^2 \sigma_a^{-2\alpha} G_a + \frac{ 1 }{2\lambda} \int \sigma_a^{1-2\alpha} V^2 w^2 G_a\ \text{(using $\lambda \sigma_a (t) \leq 1$ for $t \leq \frac{1}{4 \lambda}$)}.
\end{align}
From \eqref{enbdd}--\eqref{csp}  and the fact that $\sigma_a' \sim 1$, we obtain
\begin{align*}
& \sup_t \int_{B_4} \sigma_a^{1-2\alpha}w^2  G_a (\cdot, t) + \int \sigma_a^{1-2\alpha} w^2 \frac{|\nabla G_a|^2}{4G_a} \le N(1+\frac{1}{2  }+\alpha) \int w^2 \sigma_a^{-2\alpha} G_a \notag\\
	&\ \ \ +NN^{2\alpha}\lambda^{2\alpha+N} \int w^2+ N \int u^2 \s_a^{1-2\alpha}\chi_{B_3 \setminus B_2}G_a  \notag\\
	& \ \ \ +N \lambda \int \s_a^{1-2\A}u^2 \chi_{(0,1/4\lambda)\setminus (0,1/8\lambda)}(t)G_a+ \frac{ N }{2\lambda} \int \sigma_a^{1-2\alpha} V^2 w^2 G_a + N \int \s_a^{1-2\alpha}|\nabla w|^2G_a.
\end{align*}
  Combining this estimate with \eqref{Sob}, and inserting the result in \eqref{Vbdd}, we find
 \begin{align}\label{po1}
 	 \int \sigma_a^{1-2\alpha} V^2 w^2 G_a  &\le \|V\|_{p,q_*}^2 \left[N(1+\frac{1}{2}+\alpha) \int w^2 \sigma_a^{-2\alpha} G_a +NN^{2\alpha}\lambda^{2\alpha+N} \int w^2\right. \\
 	&\ \ \ \left.+ N \int u^2 \s_a^{1-2\alpha}\chi_{B_3 \setminus B_2}G_a +N \lambda \int \s_a^{1-2\A}u^2 \chi_{(0,1/4\lambda)\setminus (0,1/8\lambda)}(t)G_a \right. \notag\\
 	& \ \ \ \left.+ \frac{N }{2\lambda} \int \sigma_a^{1-2\alpha} V^2 w^2 G_a + N \int \s_a^{1-2\alpha}|\nabla w|^2G_a\right]. \notag
 \end{align}
We now assume that $\alpha$ is chosen so that \begin{equation}\label{choc1}\alpha \ge 4N^2(1+\|V\|_{p,q_*}^2). \end{equation}  Using $\lambda =\alpha/\delta^2$, we then have $$\frac{N \|V\|_{p,q_*}^2 }{2\lambda} \le \frac12.$$ Consequently, the term $$\|V\|_{p,q_*}^2\frac{N }{2\lambda} \int \sigma_a^{1-2\alpha} V^2 w^2 G_a$$ which appears in the right-hand side of \eqref{po1}, can be estimated as
\[
\|V\|_{p,q_*}^2\frac{N }{2\lambda} \int \sigma_a^{1-2\alpha} V^2 w^2 G_a \leq \frac 1 2 \int \sigma_a^{1-2\alpha} V^2 w^2 G_a.
\]
Absorbing this contribution into the left-hand side of \eqref{po1}, and bounding the coefficient of the first term in the right-hand side of \eqref{po1} as follows
$$(1+\frac{1}{2} +\alpha) \leq \frac{4\alpha}{3},$$  we obtain
\begin{align*}
	\frac12 \int \sigma_a^{1-2\alpha} V^2 w^2 G_a
	&  \le  \frac{\alpha^2}{3N} \int w^2 \sigma_a^{-2\alpha} G_a+ \frac{\alpha}{4N}\int \s_a^{1-2\alpha}|\nabla w|^2G_a +N N^{2\alpha}\lambda^{2\alpha+N} \int w^2 \notag\\
	&\ \ \ + \frac{ \alpha}{  4N}\int u^2 \s_a^{1-2\alpha}\chi_{B_3 \setminus B_2}G_a + N\lambda^2 \int \s_a^{1-2\A}u^2 \chi_{(0,1/4\lambda)\setminus (0,1/8\lambda)}(t)G_a .
\end{align*}
 which is the desired estimate for $\int \sigma_a^{1-2\alpha} V^2 w^2 G_a$. Inserting it in \eqref{est2}, we find for some $C$ depending on $N$ and $\delta$

\begin{align}\label{jkm1}
	&\A^2 \int \s_a^{-2\A}w^2G_a +\alpha\int \s_a^{1-2\A}|\n w|^2G_a
	\le
	\frac{2\alpha^2}{3} \int w^2 \sigma_a^{-2\alpha} G_a + \frac{\alpha}{2}\int \s_a^{1-2\alpha}|\nabla w|^2G_a \\
	&+(CN)^{2\A}\A^{2\A}\underset{t \ge 0}{\operatorname{sup}}\int w^2
	+|\n w|^2 dx+ N \alpha \int \s_a^{1-2\A}(u^2 +|\n u|^2)\chi_{B_3\setminus B_{2}}(x) G_a \notag\\ &+3N \lambda^2\int \s_a^{1-2\A}u^2 \chi_{(0,1/4\lambda)\setminus (0,1/8\lambda)}(t)G_a
	+\s(a)^{-2\A}\left(-\frac{a}{N}\int |\n w (x,0)|^2G(x,a)dx + N \A \int w^2(x,0)G(x,a)dx\right).\notag
\end{align}
In \eqref{jkm1} we have used the inequalities
\begin{align}
&\frac{\alpha}{2} \int u^2 \s_a^{1-2\alpha}\chi_{B_3 \setminus B_2}G_a + N \int \s_a^{1-2\A}(u^2 +|\n u|^2)\chi_{B_3\setminus B_{2}}(x) G_a \notag
\\
& \leq N \alpha \int \s_a^{1-2\A}(u^2 +|\n u|^2)\chi_{B_3\setminus B_{2}}(x) G_a,\notag
\end{align}
and
\begin{align}
&N^{2\A}\A^{2\A}\underset{t \ge 0}{\operatorname{sup}}\int w^2
	+|\n w|^2 dx + N N^{2\alpha}\lambda^{2\alpha+N} \int w^2 \leq   (CN)^{2\A}\A^{2\A} \underset{t \ge 0}{\operatorname{sup}}\int w^2
	+|\n w|^2 dx\notag
	\end{align}

\noindent\textbf{Absorption of the potential term.}
Under \eqref{choc1}, we absorb the first two terms on the
right-hand side of \eqref{jkm1} into the corresponding terms
on the left. After enlarging $N$, we obtain
\begin{align}\label{est3}
	&\alpha^2\int \s_a^{-2\A}w^2G_a +\alpha\int \s_a^{1-2\A}|\n w|^2G_a \\
	&\le
	N^{2\A}\A^{2\A}\underset{t \ge 0}{\operatorname{sup}}\int w^2
	+|\n w|^2 dx+ N\alpha \int \s_a^{1-2\A}(u^2 +|\n u|^2)\chi_{B_3\setminus B_{2}}(x) G_a +N \lambda^2\int \s_a^{1-2\A}u^2 \chi_{(0,1/4\lambda)\setminus (0,1/8\lambda)}(t)G_a\notag\\
	&
	+\s(a)^{-2\A}\left(-\frac{a}{N}\int |\n w (x,0)|^2G(x,a)dx + N \A \int w^2(x,0)G(x,a)dx\right).\notag
\end{align}

\textbf{Estimating the cutoff errors.}
The derivatives of the cutoffs lie away from the region where both
cutoffs equal one. On their supports we use the following bound from
\cite[Claim, p.~254]{AB}.

 \begin{equation}\label{kjo1}\s_a^{1-2\A}G_a \le N^{2\A+\frac{n}{2}} \lambda^{2\A+\frac{n}{2}}\ \text{ in the region $B_3 \times [0,1/4\lambda] \setminus B_2 \times [0,1/8\lambda].$}\end{equation}

 Furthermore since   $\phi,\psi\le 1$, we have \begin{equation}\label{kjo2}w^2
+|\n w|^2 \le N(u^2 +|\nabla u|^2).\end{equation}
From \eqref{kjo1} and \eqref{kjo2} we obtain
\begin{align}\label{kjo4}
& N^{2\A}\A^{2\A}\underset{t \ge 0}{\operatorname{sup}}\int w^2
	+|\n w|^2 dx+ N\alpha \int \s_a^{1-2\A}(u^2 +|\n u|^2)\chi_{B_3\setminus B_{2}}(x) G_a
\\
& +N \lambda^2\int \s_a^{1-2\A}u^2 \chi_{(0,1/4\lambda)\setminus (0,1/8\lambda)}(t)G_a
\notag\\
	& \leq 2N^{2\A+n/2}\la^{2\A+n/2} \underset{0\le t \le 1}{\operatorname{sup}}\int_{B_3} (u^2 +|\n u|^2)(x,t)dx. 
\notag 
\end{align}
Next, using the regularity estimate \eqref{eniq} (and writing $C_E$ in place of $|B_3|C_E^2$), we can further bound the above integral as follows
\begin{align}\label{kjo5}
& 2N^{2\A+n/2}\la^{2\A+n/2} \underset{0\le t \le 1}{\operatorname{sup}}\int_{B_3} (u^2 +|\n u|^2)(x,t)dx
\\
& \leq 	2C_E N^{2\A+n/2}\lambda^{2\A+n/2}P_{p,q}(V)\int_{Q_4}u^2(x,t)dX.
\notag
\end{align}
 Using \eqref{kjo5} in \eqref{est3}, we find
\begin{align}\label{est4}
	&\A^2 \int \s_a^{-2\A}w^2G_a +\A \int \s_a^{1-2\A}|\n w|^2G_a
	\le 2C_E N^{2\A+n/2}\lambda^{2\A+n/2}P_{p,q}(V)\int_{Q_4}u^2(x,t)dX\\
	&+\s(a)^{-2\A}\left(-\frac{a}{N}\int |\n w (x,0)|^2G(x,a)dx + N \A \int w^2(x,0)G(x,a)dx\right).\notag
\end{align}
We now bound the first term on the left-hand side of \eqref{est4}
from below. Let $0<\rho<1$ be fixed later. By the time-slice unique
 \cite[the UCP statement following Theorem~2]{KT} and the assumption
$u(\cdot,0)\not\equiv0$ in $B_1$, we have
$\int_{B_\rho}u^2(x,0)\,dx>0$ for every $0<\rho<1$.
Thus $\Theta_\rho$ is well defined. Since $\phi=1$ for
$0\leq t\leq1/(8\lambda)$ and $\psi=1$ on $B_2$, we have
\begin{align}\label{mino}
    \A^2\int \s_a^{-2\A}w^2G_a
    &\geq \A^2\int_0^{\rho^2/(8\lambda)}
        \int_{B_{2\rho}} \s_a^{-2\A}u^2(t+a)^{-n/2}
        e^{-|x|^2/(4(t+a))}\,dx\,dt \notag\\
    &\geq \A^2\int_0^{\rho^2/(8\lambda)}
        (t+a)^{-2\A-n/2}e^{-\rho^2/(t+a)}
        \int_{B_{2\rho}}u^2(x,t)\,dx\,dt.
\end{align}
In the last inequality we used $\s_a(t)\leq t+a$ and
$|x|\leq 2\rho$.

We now use Remark~\ref{crmon} to bound the last integral in
\eqref{mino} from below in terms of $\int_{B_\rho}u^2(x,0)\,dx$.
To apply the remark throughout $0<t\leq \rho^2/(8\lambda)$,
we choose $\alpha$ so that
\begin{equation}\label{chc1}
    \alpha \geq
    N\log\!\bigl(2N P_{p,q}(V)\Theta_\rho\bigr)
    +4N^2\bigl(\|V\|_{p,q_*}^2+1\bigr),
\end{equation}
where $\Theta_\rho$ is given by \eqref{theta-rho}. Since
\begin{equation}\label{moc}
    \kappa_*=\frac{2}{3-\frac np}\leq 2
\end{equation}
and $\lambda=\alpha/\delta^2$, this choice, with $N$ sufficiently
large, guarantees \eqref{tsmall2} on the indicated interval.
Applying Remark~\ref{crmon}, we obtain
\begin{align*}
    \A^2\int \s_a^{-2\A}w^2G_a
    &\geq \frac{\A^2}{N}e^{-N\|V\|_{p,q_*}^{\kappa_*}}
        \int_0^{\rho^2/(8\lambda)}
        (t+a)^{-2\A-n/2}e^{-\rho^2/(t+a)}\,dt
        \int_{B_\rho}u^2(x,0)\,dx\\
    &\geq \frac{\A^2}{N}e^{-\alpha}
        \int_{\rho^2/(16\lambda)}^{\rho^2/(8\lambda)}
        s^{-2\A-n/2}e^{-\rho^2/s}\,ds
        \int_{B_\rho}u^2(x,0)\,dx.
\end{align*}
For the second inequality, we used \eqref{chc1} to bound
$e^{-N\|V\|_{p,q_*}^{\kappa_*}}$ from below by $e^{-\alpha}$.
We then changed variables to $s=t+a$ and used
$0<a\leq\rho^2/(16\lambda)$ to restrict the interval of integration.
Since $s^{-2\A-n/2}$ is decreasing and $e^{-\rho^2/s}$ is
increasing, we obtain, using $e^{-\alpha}\geq e^{-2\lambda}$,
\begin{align}\label{les1}
    \A^2\int \s_a^{-2\A}w^2G_a
    &\geq \frac{\A^2\rho^2}{16\lambda N}
        \left(\frac{\rho^2}{8\lambda}\right)^{-2\A-n/2}
        e^{-18\lambda}\int_{B_\rho}u^2(x,0)\,dx\\
    &= \frac{\delta^4 8^{2\A+n/2}\lambda^{2\A+n/2+1}}{16N}
        (e^{9/\delta^2}\rho^2)^{-2\A}\rho^{2-n}
        \int_{B_\rho}u^2(x,0)\,dx. \notag
\end{align}
Recalling the definition of $\Theta_\rho$, we find
\begin{align}\label{les}
    \A^2\int \s_a^{-2\A}w^2G_a
    &\geq
    \frac{\delta^4 8^{2\A+n/2}\lambda^{2\A+n/2+1}}
         {16N\Theta_\rho}
    (e^{9/\delta^2}\rho^2)^{-2\A}\rho^{-n}
    \int_{Q_4}u^2(x,t)\,dX.
\end{align}
Using \eqref{les} in \eqref{est4}, we obtain
\begin{align}\label{g1}
& \frac{\delta^4 8^{2\A+\frac{n}{2}}\lambda^{2\A+\frac{n}{2}+1}}{16 N\Theta_{\rho}}(e^{9/\delta^2}\rho^2)^{-2\A}\rho^{-n} \int_{Q_4} u^2(x,t)dX  
\\
& \le  2C_E N^{2\A+n/2}\lambda^{2\A+n/2}P_{p,q}(V)\int_{Q_4}u^2(x,t)dX
\notag
\\
& +\s(a)^{-2\A}\left(-\frac{a}{N}\int |\n w (x,0)|^2G(x,a)dx + N \A \int w^2(x,0)G(x,a)dx\right)\notag.
\end{align}
In order to absorb the first term in the right-hand side of \eqref{g1} into the left-hand side, we now choose $\rho$ such that
\begin{align}\label{ro1}
	\frac{1}{2}\frac{\delta^4 8^{2\A+\frac{n}{2}}\lambda^{2\A+\frac{n}{2}+1}}{16 N\Theta_{\rho}}(e^{9/\delta^2}\rho^2)^{-2\A}\rho^{-n}\ge 2C_E N^{2\A+n/2}\lambda^{2\A+n/2}P_{p,q}(V)
\end{align}

\textbf{Controlling the time-zero boundary term.}
The lower bound furnished by the time-monotonicity estimate must dominate
the cutoff errors. We fix $\rho$ universally and use the logarithmic lower
bound on $\alpha$ in terms of $\Theta_\rho$ to make this comparison.

Since $\lambda\ge 1$ and $\rho<1$, \eqref{ro1} follows if, for a larger $N$, the following inequality holds 
\begin{align}\label{ro3}
	N^{-2\A}(e^{9/\delta^2}\rho^2)^{-2\A} \ge 64C_EN^{n/2+1} P_{p,q}(V)\Theta_{\rho}.
\end{align}
Since 
\[
\A \ge N \log(2NP_{p,q}(V)\Theta_{\rho})+4N^2(\|V\|_{p,q_*}^2+1),
\]
we have $e^{\A /N} \ge 2NP_{p,q}(V) \Theta_{\rho}.$ Therefore, \eqref{ro3} holds if $$(Ne^{9/\delta^2}\rho^2)^{-2\A} \ge  32C_EN^{n/2}e^{\A/N}.$$ The above inequality can be rewritten as \begin{equation}\label{lbn}(e^{1/(2N)}Ne^{9/\delta^2}\rho^2)^{-2\A} \ge  32C_EN^{n/2}.\end{equation} We now choose $\rho$ such that \begin{equation}\label{cho}e^{1/(2N)}Ne^{9/\delta^2}\rho^2 \leq \frac{1}{32}\end{equation} which ensures that \eqref{lbn} holds, and therefore that \eqref{ro1} is valid. Using \eqref{ro1} in \eqref{g1}, we obtain

\begin{align}
& \s(a)^{-2\A}\left(-\frac{a}{N}\int |\n w (x,0)|^2G(x,a)dx + N \A \int w^2(x,0)G(x,a)dx\right) \\&\geq \frac{\delta^4 8^{2\A+\frac{n}{2}}\lambda^{2\A+\frac{n}{2}+1}}{32 N\Theta_{\rho}}(e^{9/\delta^2}\rho^2)^{-2\A}\rho^{-n} \int_{Q_4} u^2(x,t)dX\geq 0.\notag\end{align}
In particular, we have
\begin{align}
	\frac{a}{N}\int |\n w (x,0)|^2G(x,a)dx \le N \A \int w^2(x,0)G(x,a)dx.
\end{align}
In particular, letting $\A_0=   N \log(2NP_{p,q}(V)\Theta_{\rho})+4N^2(\|V\|_{p,q_*}^2+1)$ we deduce the following inequality for a possibly larger $N$
\begin{align}
	2a\int |\n w (x,0)|^2G(x,a)dx + \frac{n}{2} \int w^2(x,0)G(x,a)dx\le N\A_0 \int w^2(x,0)G(x,a)dx.
\end{align}
We note that, since $\rho$ and $\delta$ are universal, for a larger $N$ the range $0<a\le \frac{\rho^2\delta^2}{16\A_0}$ contains $0<a\le \frac{1}{12N\A_0}$.

\textbf{From the Gaussian boundary inequality to doubling.}
Apply Lemma~\ref{do} to $w(\cdot,0)$ and use that the cutoff equals one
on $B_2$. This gives, for all $0<r<1/2$,
\begin{align}\label{doi}
	\int_{B_{2r}} u^2(x,0)dx \le M \int_{B_r} u^2(x,0)dx,
\end{align}
where $M=\exp( N^2 \log(2NP_{p,q}(V)\Theta_{\rho})+4N^3(\|V\|_{p,q_*}^2+1)).$\\
This completes the proof of Step 1.

\noindent \textbf{Step 2. The $L^{p,\infty}$ estimate.}

 Assume that $V \in L^{p,\infty}$, with $p>n$. We show that there exists a universal constant $N$ such that for all $r \le 1/2$, one has
\begin{align}\label{df12}
	\int_{B_r} u^2(x,0)dx \geq   r^{\mathcal{C}} \int_{B_1} u^2(x,0)dx,
\end{align}
where $\Theta_\rho$ is given by \eqref{theta-rho} and
\[
    \mathcal C
    =N\log\!\bigl(NP_{p,\infty}(V)\Theta_\rho\bigr)
     +N\left(\|V\|_{p,\infty}^{\frac{2p}{3p-2n}}+1\right).
\]

We proceed as in Step 1 up to \eqref{est2}, which we now recall
\begin{align}\label{est21}
	&\A^2 \int \s_a^{-2\A}w^2G_a +\alpha\int \s_a^{1-2\A}|\n w|^2G_a \le N\int \sigma_a^{1-2\alpha} V^2w^2 G_a+N^{2\A}\A^{2\A}\underset{t \ge 0}{\operatorname{sup}}\int w^2 +|\n w|^2 dx\\
	&+ N \int \s_a^{1-2\A}(u^2 +|\n u|^2)\chi_{B_3\setminus B_{2}}(x) G_a +N \lambda^2\int \s_a^{1-2\A}u^2 \chi_{(0,1/4\lambda)\setminus (0,1/8\lambda)}(t)G_a\notag\\
	&+\s(a)^{-2\A}\left(-\frac{a}{N}\int |\n w (x,0)|^2G(x,a)dx + N \A \int w^2(x,0)G(x,a)dx\right).\notag
\end{align}
As in Step 1, the main point is the estimate of $\int \s_a^{1-2\alpha}V^2 w^2G_a$, but this time we quantify the Carleman parameter $\alpha$ in terms of $\|V\|_{p,\infty}$. To obtain the sharp quantitative estimate, we bound $\int \s_a^{1-2\alpha}V^2 w^2G_a$ by first applying H\"older's inequality with exponents $p/2$ and $p/(p-2)$, which gives
\begin{align*}
	\int \sigma_a^{1-2\alpha} V^2w^2 G_a \le \|V\|_{p,\infty}^2 \int \sigma_a^{1-2\alpha} \left(\int (w \sqrt G_a)^{2p/(p-2)} dx\right)^{{(p-2)}/{p}} dt.
\end{align*}
Since $p>n$, we have $2 \le \frac{2p}{p-2} \le \frac{2n}{n-2}$. We can thus apply the interpolation inequality with $\mu =1-\frac{n}{p}$, obtaining
\begin{align*}
	\int \sigma_a^{1-2\alpha} V^2w^2 G_a \le \|V\|_{p,\infty}^2 \int \sigma_a^{1-2\alpha} \left(\int (w \sqrt G_a)^2dx\right)^{\frac{\mu}{2} \cdot 2} \left(\int (w \sqrt G_a)^{2n/(n-2)}dx\right)^{(1-\mu)\frac{n-2}{2n}\cdot 2}dt.
\end{align*}
Next, the Gagliardo--Nirenberg--Sobolev (GNS) inequality, applied at each time level, gives
\begin{align*}
	\int \sigma_a^{1-2\alpha} V^2w^2 G_a &\le \|V\|_{p,\infty}^2 \int \sigma_a^{1-2\alpha} \left(\int (w \sqrt G_a)^2 dx\right)^{\mu} \left(\int |\nabla(w \sqrt G_a)|^2 dx\right)^{(1-\mu)}\\
	& \le \|V\|_{p,\infty}^2 \int \sigma_a^{1-2\alpha} \left(\int (w \sqrt G_a)^2 dx\right)^{\mu} \left(\int \frac{|\nabla G_a|^2}{2G_a} w^2 dx+2\int |\nabla w|^2 G_a dx\right)^{(1-\mu)}.
\end{align*}
We next apply the Hardy inequality in Lemma \ref{Hardy} to the integral $\int_{\R^n \times \{t+a\}} \frac{|\nabla G_a|^2}{2G_a} w^2 dx$ and find
\begin{align}\label{ha2}
	\int \sigma_a^{1-2\alpha} V^2w^2 G_a &\le C \|V\|_{p,\infty}^2 \int \sigma_a^{1-2\alpha} \left(\int (w \sqrt G_a)^2 dx\right)^{\mu} \left(\int  \frac{w^2}{t+a}G_a dx+2\int |\nabla w|^2 G_a dx\right)^{(1-\mu)} \notag\\
&\le C \|V\|_{p,\infty}^2 \left[ \int \sigma_a^{-2\alpha+ \mu} w^2  G_a + \int \sigma_a^{1-2\alpha} \left(\int (w \sqrt G_a)^2 dx\right)^{\mu}\left(\int |\nabla w|^2 G_a dx\right)^{(1-\mu)}dt\right] \notag\\
& = C \|V\|_{p,\infty}^2 \left[ \int \sigma_a^{-2\alpha+ \mu} w^2  G_a + \int \sigma_a^{\mu} \left(\int \s_a^{-2\alpha}w^2  G_a dx\right)^{\mu}\left(\int \s_a^{1-2\alpha}|\nabla w|^2 G_a dx\right)^{(1-\mu)}dt\right]
\end{align}
where in the second inequality we have used $(A+B)^{1-\mu} \le A^{1-\mu}+B^{1-\mu}$, and $\sigma_a \sim t+a$, whereas in the final equality in \eqref{ha2} we have used
$$\sigma_a^{1-2\alpha} = \sigma_a^{\mu}\s_a^{-2\A \mu}\s_a^{(1-\mu)(1-2\alpha)}.$$

Since $\sigma_a \sim t+a \lesssim \alpha^{-1}$ and $\mu>0$, we have $\sigma_a^{\mu} \le \alpha^{-\mu}$ and therefore the first term in the right-hand side of \eqref{ha2} can be estimated as follows
\begin{equation}\label{iu1}
C \|V\|_{p,\infty}^2 \int \sigma_a^{-2\alpha+ \mu} w^2  G_a \leq C \|V\|_{p,\infty}^2 \alpha^{-\mu} \int \sigma_a^{-2\alpha} w^2  G_a.\end{equation}
For the second term in \eqref{ha2}, we use $$\sigma_a^{\mu} \le \alpha^{-\mu}=\alpha^{-(2\mu-1)\mu}\alpha^{-2\mu(1-\mu)}$$
 combined with Young's inequality, obtaining
 \begin{align}\label{iu2}
& C \|V\|_{p,\infty}^2 \int \sigma_a^{\mu} \left(\int \s_a^{-2\alpha}w^2  G_a dx\right)^{\mu}\left(\int \s_a^{1-2\alpha}|\nabla w|^2 G_a dx\right)^{(1-\mu)}dt\\
& \leq C  \|V\|_{p,\infty}^2 \mu \alpha^{1-2\mu} \int \sigma_a^{-2\alpha}  w^2  G_a + C  \|V\|_{p,\infty}^2 (1-\mu)  \alpha^{-2\mu} \int \sigma_a^{1-2\alpha}|\nabla w|^2G_a.\notag\end{align}

 Consequently, \eqref{ha2} gives
\begin{align*}
	\int \sigma_a^{1-2\alpha} V^2w^2 G_a &\le C \|V\|_{p,\infty}^2 \alpha^{-\mu} \int \sigma_a^{-2\alpha} w^2  G_a dt\\
	& + C \|V\|_{p,\infty}^2 \big[\mu \alpha^{1-2\mu} \int \sigma_a^{-2\alpha}w^2G_a dt+(1-\mu) \alpha^{-2\mu}\int \sigma_a^{1-2\alpha}|\nabla w|^2G_a dt\big].
\end{align*}
 Combining like terms, and using $-\mu \le 1-2\mu$, which holds since $\mu\le 1$, we have
\begin{align*}
	\int \sigma_a^{1-2\alpha} V^2w^2 G_a &\le N \|V\|_{p,\infty}^2 \alpha^{1-2\mu} \int \sigma_a^{-2\alpha}  w^2  G_a + N \alpha^{-2\mu} \|V\|_{p,\infty}^2 \int \sigma_a^{1-2\alpha}|\nabla w|^2G_a.
\end{align*}
If we choose $\alpha \ge N^3(\|V\|_{p,\infty}^{2/(1+2\mu)}+1)$, and use this choice in the above inequality, we obtain the desired estimate
\begin{align}\label{Vinf}
	\int \sigma_a^{1-2\alpha} V^2w^2 G_a &\le \frac{\alpha^2}{N^2} \int \sigma_a^{-2\alpha}  w^2  G_a + \frac{\alpha}{N^2} \int \sigma_a^{1-2\alpha}|\nabla w|^2G_a.
\end{align}
Inserting \eqref{Vinf} in \eqref{est21} and simplifying, we obtain
\begin{align*}
	&\left(\A^2-\frac{\alpha^2}{N} \right) \int \s_a^{-2\A}w^2G_a +\left(\alpha-\frac{\alpha}{N}\right)\int \s_a^{1-2\A}|\n w|^2G_a \le N^{2\A}\A^{2\A}\underset{t \ge 0}{\operatorname{sup}}\int (w^2 +|\n w|^2) dx
	\\
	&\ \ \ \ \ \ + N \int \s_a^{1-2\A}(u^2 +|\n u|^2)\chi_{B_3\setminus B_{2}}(x) G_a
	+N \lambda^2\int \s_a^{1-2\A}u^2 \chi_{(0,1/4\lambda)\setminus (0,1/8\lambda)}(t)G_a \\
& \ \ \ \ \ \	+\s(a)^{-2\A}\left(-\frac{a}{N}\int |\n w (x,0)|^2G(x,a)dx + N \A \int w^2(x,0)G(x,a)dx\right).\notag
\end{align*}
Increasing $N$ if necessary, we thus have
\begin{align}\label{est211}
	&\A^2 \int \s_a^{-2\A}w^2G_a +\alpha\int \s_a^{1-2\A}|\n w|^2G_a \le N^{2\A}\A^{2\A}\underset{t \ge 0}{\operatorname{sup}}\int (w^2 +|\n w|^2) dx\\
	&+ N \int \s_a^{1-2\A}(u^2 +|\n u|^2)\chi_{B_3\setminus B_{2}}(x) G_a +N \lambda^2\int \s_a^{1-2\A}u^2 \chi_{(0,1/4\lambda)\setminus (0,1/8\lambda)}(t)G_a\notag\\
	&+\s(a)^{-2\A}\left(-\frac{a}{N}\int |\n w (x,0)|^2G(x,a)dx + N \A \int w^2(x,0)G(x,a)dx\right).\notag
\end{align}
This inequality has the same form as \eqref{est3} in Step~1.
The rest of the argument proceeds as in Step~1, using the
regularity estimate \eqref{eniq} and Lemma~\ref{mon} with
$q=\infty$. The cutoff factor is therefore $P_{p,\infty}(V)$,
and the power from Lemma~\ref{mon} is controlled by
\[
    \frac{1}{2-n/p}\leq \frac{2p}{3p-2n}.
\]
This completes the proof of Step~2.

\textbf{Step 3. General mixed norms by truncation in time.}

We finally consider the case $q_*<q<\infty$, where $q_*$ is given
in Remark~\ref{crmon}. For $L\geq1$, let
\[
    i_L(t)=
    \begin{cases}
        1, & \|V(\cdot,t)\|_{L^p(B_4)}\leq L,\\
        0, & \|V(\cdot,t)\|_{L^p(B_4)}>L.
    \end{cases}
\]
We write $V=V_1+V_2$, where $V_1=i_LV$ and $V_2=(1-i_L)V$.
Applying the Carleman estimate \eqref{carl} to $w$ as in Step~1,
we use $|V|^2\leq 2|V_1|^2+2|V_2|^2$. We apply the $L^{p,\infty}$ absorption estimate \eqref{Vinf}
from Step~2 to $V_1$ and the $L^{p,q_*}$ absorption estimate
from Step~1 to $V_2$. Thus, with
$\beta=\frac{2p}{3p-2n}$, the potential term can be absorbed for
\[
    \alpha\geq N\bigl(
        1+\|V_1\|_{p,\infty}^{\beta}+\|V_2\|_{p,q_*}^2
    \bigr).
\]
The decomposition $V=V_1+V_2$ is used only to estimate the
potential term in the Carleman inequality. In particular, the
$L^{p,\infty}$ estimate \eqref{Vinf} from Step~2 controls the
contribution of $V_1$. The cutoff errors are controlled by
applying \eqref{eniq} to $u$, which solves \eqref{meq} with the
full potential $V\in L^{p,q}$. Thus the cutoff estimate
\eqref{kjo5} carries the factor $P_{p,q}(V)$. We also apply
Lemma~\ref{mon} to $u$ with the full potential $V$. Write $\kappa_{\mathrm{mon}}=(2-n/p-1/q)^{-1}$ for the
exponent in Lemma~\ref{mon}. To apply the lemma throughout
$0<t\leq\rho^2/(8\lambda)$ and to control the cutoff errors,
we also impose
\[
    \alpha\geq N\left[
        \log\!\bigl(NP_{p,q}(V)\Theta_\rho\bigr)
        +1+\|V\|_{p,q}^{\kappa_{\mathrm{mon}}}
    \right].
\]Indeed, with this choice the interval
$0<t\leq\rho^2/(8\lambda)$ lies in the range of \eqref{tsmall},
and the factor $e^{-N\|V\|_{p,q}^{\kappa_{\mathrm{mon}}}}$
in the lower bound from Lemma~\ref{mon} is bounded below by
$e^{-\alpha}$. Here $\rho$ is fixed as in Step~1, with universal
constants enlarged if necessary. We can then follow the
time-zero boundary estimate and doubling argument of Step~1.
The resulting exponent in \eqref{df}, with $\Theta_\rho$
in place of $\Theta$, is bounded above by
\[
    N\log\!\bigl(NP_{p,q}(V)\Theta_\rho\bigr)
    +N\bigl(
        1+\|V\|_{p,q}^{\kappa_{\mathrm{mon}}}
        +\|V_1\|_{p,\infty}^{\beta}
        +\|V_2\|_{p,q_*}^2
    \bigr).
\]

By construction, $\|V_1\|_{p,\infty}\leq L$. On the support
of $V_2$, the inequality $\|V(\cdot,t)\|_{L^p(B_4)}>L$ and
the condition $q>q_*$ give
\begin{align*}
    \|V_2\|_{p,q_*}^2
    &= \left(
        \int_{\{t:\,\|V(\cdot,t)\|_{L^p(B_4)}>L\}}
        \|V(\cdot,t)\|_{L^p(B_4)}^{q_*}\,dt
       \right)^{2/q_*}\\
    &\leq L^{2-2q/q_*}\|V\|_{p,q}^{2q/q_*}.
\end{align*}
When $\|V\|_{p,q}\geq1$, we balance the two terms by taking
\begin{equation}\label{equate}
    L^\beta=L^{2-2q/q_*}\|V\|_{p,q}^{2q/q_*}.
\end{equation}
When $\|V\|_{p,q}<1$, we take $L=1$. Thus in both cases we set
\begin{equation}\label{equa1}
    L=\max\!\left\{
        1,\ \|V\|_{p,q}^{\frac{2q/q_*}{\beta+2q/q_*-2}}
    \right\}.
\end{equation}
With this choice,
\[
    \|V_1\|_{p,\infty}^{\beta}+\|V_2\|_{p,q_*}^2
    \leq 2\bigl(1+\|V\|_{p,q}^{\kappa}\bigr),
    \qquad
    \kappa=\frac{\beta(2q/q_*)}{\beta+2q/q_*-2}.
\]
Substituting the definitions of $q_*$ and $\beta$, we obtain
\[
    \kappa
    =\frac{2pq}{q(3p-2n)-4p}
    =\frac{1}{\frac32-\frac np-\frac2q}.
\]
Since $\kappa_{\mathrm{mon}}\leq\kappa$, the contribution of
$\|V\|_{p,q}^{\kappa_{\mathrm{mon}}}$ is bounded by
$1+\|V\|_{p,q}^{\kappa}$. Moreover,
\[
    \log\!\bigl(NP_{p,q}(V)\Theta_\rho\bigr)
    =\log(N\Theta_\rho)+2m\log(1+\|V\|_{p,q}),
\]
and $2m\log(1+\|V\|_{p,q})$ is bounded by
$C(1+\|V\|_{p,q}^{\kappa})$. This gives the exponent in
\eqref{df} with $\Theta_\rho$ in place of $\Theta$.

It remains to replace $\Theta_\rho$ by $\Theta$. We use the
covering argument of \cite[pages 252--254]{AB}, keeping track of
the dependence on the potential. Set
\[
 E=\int_{Q_4}u^2\,dX,\qquad M=\|V\|_{p,q},\qquad
 E_*=C(1+M)^dE,
\]
where $C$ and $d$ are chosen so that the initial masses in the
fixed balls below are bounded by $E_*$. This follows from
\eqref{eniq}.

Let $r_0>0$ be a sufficiently small universal radius and write
$m(z)=\int_{B_{r_0}(z)}u^2(x,0)\,dx$. The fixed-scale doubling
estimate, applied after translation and a fixed parabolic rescaling
inside $Q_4$, gives, whenever $m(z)>0$,
\[
 m(z)\leq e^{C(1+M^\kappa)}
 \left(\frac{E_*}{m(z)}\right)^C
 \int_{B_{r_0/2}(z)}u^2(x,0)\,dx.
\]
The translated coefficient and mixed-norm bounds are controlled by
the original bounds because the rescaling is fixed. If
$|z-z'|\leq r_0/2$, the last ball is contained in $B_{r_0}(z')$;
therefore
\[
 \frac{m(z')}{E_*}\geq e^{-C(1+M^\kappa)}
 \left(\frac{m(z)}{E_*}\right)^{C+1}.
\]
Join the origin to each center of a finite cover of $B_1$ by a chain
of overlapping balls. The number of steps is universal. Since one
ball in the cover contains a fixed fraction of the $B_1$ mass,
iteration gives constants $C>0$ and $\beta\in(0,1)$ such that
\[
 \int_{B_1}u^2(x,0)\,dx
 \leq C e^{C(1+M^\kappa)}m(0)^\beta E_*^{1-\beta}.
\]
This also propagates positivity of the initial mass along the chain.
Taking logarithms and using
$\log(1+M)\leq C(1+M^\kappa)$, we obtain
\[
 \log\Theta_{r_0}
 \leq C\log(N\Theta)+C(1+M^\kappa),
\]
after increasing the constants. A fixed adjustment of the radius
in \eqref{cho} therefore gives the exponent in \eqref{df}. This
completes the proof of the theorem.

\end{proof}

\section{Unique continuation at infinity (Proof of Theorem \ref{main1})}\label{s:2}
The proof follows the rescaling strategy of \cite{EKPV}. For the
rescaled equation, we use the cylinder
\[
    \mathcal Q_R:=B_4\times[0,4/R^2].
\]
In Lemma~\ref{imon}, we bound the spatial $L^2$ norm at small
positive times from below in terms of the time-zero norm.
Lemma~\ref{scaleL} then gives two lower bounds at $t=0$: one for
a Gaussian-weighted integral and one for the $L^2$ norm on small
balls. Scaling back gives \eqref{estdes1} and \eqref{estdes2},
respectively.

\begin{lemma}\label{imon}
	Let $u$ be a solution to $u_t+\Delta u=R^2V(Rx,R^2t)u$ in $\mathcal Q_R$ with $V \in L^{p,q}(\R^{n} \times [0,\infty))$, $|u(x,t)| \le Me^{MR^2}$ and $\|u(\cdot,0)\|_{L^2(B_\rho)} \ge \zeta R^{-n/2}$ . Then there exists a constant $N$, depending on $n$, $p$, $q$, $M$, $\|V\|_{p,q}$ and $\zeta$ but not on $\rho$, such that the following inequality holds:
	\begin{align}
		N\int_{B_{2\rho}} u^2(x,t)dx \ge R^{-n}
	\end{align}
	for all $0<t<\rho^2/NR^2$ and $R >N/\rho.$
\end{lemma}

\begin{proof}
We first prove the lemma when $\rho=1$, and then treat the general
case by rescaling. We define
\begin{equation}\label{vr}
    V_R(x,t)=R^2V(Rx,R^2t).
\end{equation}
In applying \eqref{eniq} on $\mathcal Q_R$, we work on cylinders
of spatial radius comparable to $R^{-1}$. More precisely, for
$x_0\in B_3$ and $h=(2R)^{-1}$, apply \eqref{eniq} to
$\widehat u(z,s)=u(x_0+hz,h^2s)$ on $B_4\times[0,16]$.
For $R\geq2$, its image is contained in $\mathcal Q_R$.
The rescaled potential is
\[
    h^2 V_R(x_0+hz,h^2s)=\tfrac14 V(Rx_0+z/2,s/4),
\]
whose mixed norm is bounded independently of $R$ and $x_0$.
The change of variables in the $L^2$ norm contributes
$h^{-(n+2)/2}$, and the spatial gradient contributes an additional
factor $h^{-1}$. Squaring the resulting estimate gives
\begin{equation}\label{landis-scaled-regularity}
    \sup_{B_3\times[0,R^{-2}]}
    \bigl(|u|^2+|\nabla u|^2\bigr)
    \leq C R^{n+4}\int_{\mathcal Q_R}u^2\,dX.
\end{equation}
Here $C_E$ may depend on $\|V\|_{p,q}$ but is independent of $R$.
Proceeding as in the proof of Lemma~\ref{mon} up to \eqref{derH},
and using \eqref{landis-scaled-regularity} to bound the cutoff
error, we find
	\begin{align}
		&\frac{d}{dt} \left[ \exp\left( N\int_0^t (\|V_R(\cdot, s)\|_{L^p}^{1/\theta_1} + \|V_R(\cdot, s)\|_{L^p}|s|^{-1+\theta_1}) \, ds \right) H(t) \right] \\
		&\ge -\exp\left( N\int_0^t (\|V_R(\cdot, s)\|_{L^p}^{1/\theta_1} + \|V_R(\cdot, s)\|_{L^p}|s|^{-1+\theta_1}) \, ds \right)NR^{n+4}e^{-\frac{1}{Nt}}\int_{\mathcal Q_R}u^2\,dX. \notag
	\end{align}
	Recall that $\theta_1=1-\frac{n}{2p}$, see \eqref{th1}.
Since $|\mathcal Q_R|=4|B_4|R^{-2}$ and $|u|\leq Me^{MR^2}$,
we have
\[
    R^{n+4}\int_{\mathcal Q_R}u^2\,dX
    \leq C R^{n+2}e^{2MR^2}
    \leq C e^{C_0 R^2}.
\]
For $0<t<c_*/R^2$, with $0<c_*\leq 1$ sufficiently small,
$C_0R^2\leq 1/(2Nt)$, and hence
\[
    R^{n+4}e^{-1/(Nt)}\int_{\mathcal Q_R}u^2\,dX
    \leq C e^{-1/(2Nt)}.
\]
Thus the additional power of $R$ from the regularity estimate
is absorbed into the exponential decay. Renaming the constant
in the exponential, we have
    \begin{align}\label{iderH}
		&\frac{d}{dt} \left[ \exp\left( N\int_0^t (\|V_R(\cdot, s)\|_{L^p}^{1/\theta_1} + \|V_R(\cdot, s)\|_{L^p}|s|^{-1+\theta_1}) \, ds \right) H(t) \right] \\
		&\ge -\exp\left( N\int_0^t (\|V_R(\cdot, s)\|_{L^p}^{1/\theta_1} + \|V_R(\cdot, s)\|_{L^p}|s|^{-1+\theta_1}) \, ds \right)Ne^{-\frac{1}{Nt}}. \notag
	\end{align}

	We next estimate the integrals appearing in \eqref{iderH}. First, we note that by a change of variables one has for almost every $s$
	\begin{align}
		\left(\int_{B_4} |R^2 V(Rx,R^2s)|^p \, dx\right)^{1/p}=\frac{R^2}{R^{n/p}} \|V(\cdot, R^2s )\|_{B_{4R}} \le \frac{R^2}{R^{n/p}} \|V(\cdot, R^2s )\|_{L^p(\mathbb{R}^n)}.
	\end{align}

	For the first term, H\"older's inequality with exponents $\theta_1 q$ and $\frac{\theta_1 q}{\theta_1 q-1}$ (note that $\theta_1 q = q - \frac{nq}{2p} > 1$ since $\frac{n}{2p}+\frac{1}{q}<1$) gives
	\begin{align*}
		\frac{R^{2/\theta_1}}{R^{n/p\theta_1}}\int_0^t \|V(\cdot, R^2s)\|_{L^p}^{1/\theta_1} \, ds &= \frac{R^{2/\theta_1}}{R^{\frac{n}{p\theta_1}+2}}\int_0^{R^2t} \|V(\cdot, s)\|_{L^p}^{1/\theta_1} \, ds\\
		&\le \frac{R^{2/\theta_1}}{R^{\frac{n}{p\theta_1}+2}}\left(\int_0^1 \|V(\cdot, s)\|_{L^p}^{q} \, ds \right)^{1/(\theta_1 q)}\\
		&\le \left(\frac{R^{2}}{R^{\frac{n}{p}+2\theta_1}}\right)^{1/\theta_1} \|V\|_{p,q}^{1/\theta_1} =\|V\|_{p,q}^{1/\theta_1}.
	\end{align*}
	Here we have used the relation $\frac{n}{p}+2\theta_1=2$. For the second term, H\"older's inequality with exponents $q$ and $\frac{q}{q-1}$ similarly gives
	\begin{align*}
		\frac{R^2}{R^{n/p}}\int_0^t \|V(\cdot, R^2s)\|_{L^p}|s|^{-1+\theta_1} \, ds &=\frac{R^2 R^{2-2\theta_1}}{R^{n/p}R^2}\int_0^{R^2t} \|V(\cdot, s)\|_{L^p}|s|^{-1+\theta_1} \, ds\\
		&\le \left( \int_0^1 \|V(\cdot, s)\|_{L^p}^q \, ds \right)^{1/q} \left(\int_0^1 s^{\frac{(-1+\theta_1)q}{q-1}} \, ds \right)^{(q-1)/q} \\
		&\le N \|V\|_{p,q} t^{-1+\theta_1 +\frac{q-1}{q}}\Big|_{0}^1 \le N \|V\|_{p,q}.
	\end{align*}
	In the first inequality we have used $R^{2-2\theta_1}=R^{n/p}$, and in the last one the fact that $\frac{n}{2p}+\frac{1}{q}<1$ ensures $$-1+\theta_1 +\frac{q-1}{q}= \frac{\theta_1 q-1}{q} = 1 - \frac{n}{2p} - \frac{1}{q} > 0.$$ Therefore, increasing $N$ if necessary, so that $N \ge \|V\|_{p,q}$, we conclude
	\begin{equation}\label{intert}\exp\left( N\int_0^t (\|V_R(\cdot, s)\|_{L^p}^{1/\theta_1} + \|V_R(\cdot, s)\|_{L^p}|s|^{-1+\theta_1}) \right) \le e^{N^2}.\end{equation}
	 In what follows, we again rename $N^2$ as $N$.

	Integrating \eqref{iderH} over the interval $(0,t)$, and using \eqref{intert} and the fact that $\lim_{t \to 0^+} H(t) = u^2(y,0)$ for $y \in B_1$, we obtain
	\begin{align}\label{iintp}
		&e^N\int f^2(x,t) {G}(x,t;y,0) \, dx \\
		&\ge u^2(y,0) - Ne^Nte^{-\frac{1}{Nt}}. \notag
	\end{align}
	We next integrate this inequality with respect to the variable $y$ over $B_1$. Interchanging the order of integration, and using the conservation property of the heat kernel $\int {G}(x,t;y,0) \, dy = 1$, we deduce
	\begin{align}\label{imonp}
		N \int_{B_2} u^2(x,t) \, dx &\ge N \int_{B_2} f^2(x,t) \, dx \notag \\
		&\ge \int_{B_1}u^2(x,0) \, dx - Nte^{-\frac{1}{Nt}} \notag\\
		&\ge R^{-n}\zeta^2 - Ce^{-c R^2} \ge \frac{\zeta^2}{2}R^{-n},
	\end{align}
	provided that $t<c_*/R^2$ and $R>N$ is large enough that
$CR^n e^{-cR^2}\leq\zeta^2/2$. Thus, increasing $N$ if necessary (so as to absorb the factor $2/\zeta^2$), we obtain
	\begin{align}\label{imonp1}
		N \int_{B_2} u^2(x,t) \, dx \ge R^{-n}
	\end{align}
	for $t < 1/NR^2$. This completes the proof when $\rho=1$.

	Suppose now that the hypothesis of the lemma holds for some $\rho \in (0,1)$, i.e., that
	$$\|u(\cdot,0)\|_{L^2(B_\rho)} \ge \zeta R^{-n/2}.$$

	In this case we define $u_\rho(y,s)=u(\rho y,\rho^2s)$.
By a change of variables, $u_\rho$ solves the rescaled equation with
$R$ replaced by $\rho R$ in $\mathcal Q_{\rho R}$, and
$\|u_\rho(\cdot,0)\|_{L^2(B_1)}\geq\zeta(\rho R)^{-n/2}$.
Its growth bound is still $|u_\rho|\leq Me^{MR^2}$. We repeat the
preceding argument with $\rho R$ in the equation and in
\eqref{landis-scaled-regularity}, while keeping $R$ in the growth
bound. Since $\rho R\leq R$, the corresponding cutoff error is
absorbed for $s<c_*/R^2$ with the same $c_*$. Also
$(\rho R)^2s\leq1$ on this interval, so the estimate of the integrating
factor applies at scale $\rho R$. The remaining error is
$O(e^{-cR^2})$ and is bounded by
$\frac12\zeta^2(\rho R)^{-n}$ for $R$ large enough. Therefore,
	\begin{align*}
		N \int_{B_2} u_\rho^2(y,s) \, dy \ge (\rho R)^{-n}
	\end{align*}
	for $s<1/(NR^2)$ and $R\rho>N$. By a change of variables, this gives
	\begin{align*}
		N \int_{B_{2\rho}} u^2(x,\rho^2 s) \, dx \ge R^{-n}.
	\end{align*}
	Setting $t=\rho^2 s$, we see that the above inequality holds when $t < \rho^2/N R^2$. This completes the proof of the lemma.
	
\end{proof}

We next establish the analogue of \cite[Lemma 5]{EKPV}, which provides lower bounds for the rescaled solution.
\begin{lemma}\label{scaleL}
	Let $(p,q)$ satisfy \eqref{pq}.  Given $\zeta \in (0,1]$, there exist constants $N > 1$ and $\rho \in (0,1]$, depending on $n$, $\|V\|_{p,q}$, $M$, and $\zeta$ such that if $u$ satisfies $\Delta u+u_t=R^2V(Rx,R^2t)u$ in $\mathcal Q_R$ with $||u||_{\infty}  \leq e^{MR^2}$ and $\|u(\cdot, 0)\|_{L^2(B_\rho)} \ge \zeta R^{-n/2}$,  then the  following hold:
	\begin{itemize}
		\item[(i)] $\int_{B_4} u^2(\cdot, 0)e^{-R^2|x|^2/4\ve} \, dx \ge e^{-NR^2 \log(1/\ve)},$ when $0< \ve <1/N, \ R\ge N.$
		\item[(ii)] $\int_{B_r}u^2(\cdot, 0) \ge e^{-NR^2 \log(N/r)},$ when $0< r <1/2, \ R\ge N.$
	\end{itemize}
\end{lemma}

\begin{proof}
 Let $V_R$ be as in \eqref{vr}. We begin with the proof of (i).
If $q=\infty$, we set $V_1=V_R$ and $V_2=0$. If $q<\infty$,
we decompose $V_R=V_1+V_2$ as in Step~3 of the proof of
Theorem~\ref{main}, using the truncation level $L$ given by
\eqref{equa1} with $V_R$ in place of $V$.

We apply the Carleman estimate \eqref{carl} to
$w(x,t)=u(x,t)\psi(x)\phi(t)$, with the same spatial and
temporal cutoffs as in the proof of Theorem~\ref{main}.
Using $|V_R|^2\leq 2|V_1|^2+2|V_2|^2$, we estimate the
contribution of $V_1$ as in Step~2 and that of $V_2$ as in
Step~1. With $\kappa=(\frac32-\frac np-\frac2q)^{-1}$, the
potential term can be absorbed whenever
\begin{equation}\label{try1}
    \alpha\geq N\left(1+\|V_R\|_{L^{p,q}(\mathcal Q_R)}^\kappa\right).
\end{equation}
We also take $\alpha\geq R^2$, so that the time cutoff is
supported in $[0,R^{-2}]$. Using the scaled regularity estimate
\eqref{landis-scaled-regularity} in the cutoff error, we obtain	
 \begin{align}\label{iet}
& \alpha^2 \int \sigma_a^{-2\alpha}w^2G_a + \alpha \int \sigma_a^{1-2\alpha}|\nabla w|^2G_a
\\
&\le 2C_E N^{2\alpha+n/2}\lambda^{2\alpha+n/2}R^{n+4}\int_{\mathcal Q_R}u^2(x,t)\,dX 
\notag\\
&\quad + \sigma(a)^{-2\alpha}\left(-\frac{a}{N}\int |\nabla w (x,0)|^2G(x,a) \, dx + N \alpha \int w^2(x,0)G(x,a) \, dx\right).\notag
\end{align}
We retain the fixed $\delta\in(0,1)$ supplied by
Proposition~\ref{Prop_Carleman}, and write
\begin{equation}\label{alb}
 \lambda=\alpha/\delta^2.
\end{equation}
We then observe that by a change of variables
	\begin{equation}\label{vr1}
	\|V_R\|^\kappa_{L^{p,q}(\mathcal Q_R)} \le R^{2\kappa} R^{-\kappa \left(\frac{n}{p}+\frac{2}{q}\right)} \|V\|_{p,q}^{\kappa}= R^{\frac{2-\frac{n}{p}-\frac{2}{q}}{\frac{3}{2}-\frac{n}{p}-\frac{2}{q}}} \|V\|_{p,q}^{\kappa}.
	\end{equation}
	 We observe that \eqref{pq} is equivalent to
	\begin{equation}\label{pq1}
	\frac{n}{p} + \frac{2}{q} < 1.\end{equation}
If we set $y= \frac{n}{p} +\frac{2}{q}$, then for the function $$H(y)\overset{def}= \frac{2-y}{\frac{3}{2}-y},$$ we find that the maximum of $H$ in $[0,1]$ is attained at $y=1$, where $H$ takes the value $2$. Therefore, for $(p,q)$ satisfying \eqref{pq} (or, equivalently, \eqref{pq1}), the exponent of $R$ in \eqref{vr1} is bounded from above by $2$. It follows that for $R>1$
\begin{equation}\label{vr2}
\|V_R\|^\kappa_{L^{p,q}(\mathcal Q_R)}\leq R^2 \|V\|_{p,q}^{\kappa}.
\end{equation}
	
    In view of \eqref{vr2}, we fix $\alpha=C_\alpha R^2$,
where $C_\alpha$ is sufficiently large to satisfy \eqref{try1}.
We also choose $C_\alpha$ so that
$\rho^2/(8\lambda)\leq\rho^2/(C_0R^2)$, where $C_0$ is the
constant in Lemma~\ref{imon}.
Using the growth bound for $u$ and
$|\mathcal Q_R|=4|B_4|R^{-2}$, we also have
	\begin{align}\label{eo}
		2C_E R^{n+4}\int_{\mathcal Q_R}u^2\,dX \le C R^{n+2}e^{2MR^2} \le N\alpha e^\alpha.
	\end{align}
	Using \eqref{mino} to bound from below the first term in the left-hand side of \eqref{iet}, we obtain from \eqref{iet}, for some $\rho \in (0,1)$ to be fixed later,
	\begin{align}\label{iet1}
		\alpha^2 \int_0^{\rho^2/8\lambda} \int_{B_{2\rho}}(t+a)^{-2\alpha-n/2}u^2e^{-\rho^2/(t+a)}
		&\le NN^{2\alpha+n/2}\alpha^{2\alpha+n/2+1}e^{\alpha} \\
		& + \sigma(a)^{-2\alpha}\left(-\frac{a}{N}\int |\nabla w (x,0)|^2G(x,a) \, dx + N \alpha \int w^2(x,0)G(x,a) \, dx\right).\notag
	\end{align}
	\,For the fixed $\rho$, take $R>C_0/\rho$. By the choice of
$C_\alpha$, the time interval $0<t\leq\rho^2/(8\lambda)$ lies in
the range of Lemma~\ref{imon}.
Thus Lemma~\ref{imon} gives
\[
    \int_{B_{2\rho}}u^2(x,t)\,dx
    \geq \frac{1}{NR^n}
    \geq \frac{(2\rho)^n}{NR^n},
\]
where we choose $\rho<1/2$. Using this estimate in the
left-hand side of \eqref{iet1}, we obtain
\begin{align}\label{iet2}
& \frac{\alpha^2(2\rho)^n}{NR^n} \int_0^{\rho^2/8\lambda} (t+a)^{-2\alpha-n/2}e^{-\rho^2/(t+a)}
\le NN^{2\alpha+n/2}\alpha^{2\alpha+n/2+1}e^{\alpha} 
\\
&\quad + \sigma(a)^{-2\alpha}\left(-\frac{a}{N}\int |\nabla w (x,0)|^2G(x,a) \, dx + N \alpha \int w^2(x,0)G(x,a) \, dx\right).\notag
\end{align}
Arguing as in the proof of \eqref{les1}, and taking $0<a\leq\rho^2/(16\lambda)$, we find
\begin{align}\label{iet3_pre}
& \frac{\alpha^2(2\rho)^n \rho^2}{16\lambda NR^n} \left(\frac{8\lambda}{\rho^2}\right)^{2\alpha +n/2}e^{-16 \lambda}
 \le NN^{2\alpha+n/2}\lambda^{2\alpha+n/2+1}e^{\alpha} 
\\
& + \sigma(a)^{-2\alpha}\left(-\frac{a}{N}\int |\nabla w (x,0)|^2G(x,a) \, dx + N \alpha \int w^2(x,0)G(x,a) \, dx\right).
\notag
\end{align}
	
Let $\mathcal L$ denote the left-hand side of \eqref{iet3_pre}
and let $\mathcal E$ be the first term on its right-hand side.
For a fixed constant $K>1$, independent of $R$ and $\rho$, direct
calculation gives
\[
 \frac{\mathcal L}{\mathcal E}
 \geq c\,\rho^2\delta^4R^{-n}
 \left(\frac{64e^{-16/\delta^2-1}}{K^2\rho^4}\right)^\alpha,
\]
where $c>0$ is independent of $R$ and $\rho$. Choose
$\rho\in(0,1/2)$ so small that the quantity in parentheses is
greater than $1$. Since $\alpha=C_\alpha R^2$, we then have
$\mathcal L\geq2\mathcal E$ for all sufficiently large $R$.
Consequently, \eqref{iet3_pre} gives
\begin{equation}\label{iet3}
 \sigma(a)^{-2\alpha}
 \left(-\frac aN\int|\nabla w(x,0)|^2G(x,a)\,dx
       +N\alpha\int w^2(x,0)G(x,a)\,dx\right)
 \geq\frac{\mathcal L}{2}>0.
\end{equation}
Set $a=\varepsilon/R^2$, with $\varepsilon$ sufficiently small
that $a\leq\rho^2/(16\lambda)$. Using $\sigma(a)\geq a/C$ in
\eqref{iet3} and discarding the nonpositive gradient term, we find
\[
 \int w^2(x,0)G(x,a)\,dx
 \geq c\,(c'\varepsilon)^{2\alpha},
\]
where $c,c'>0$ are independent of $R$ and $\varepsilon$. Here the
factor $R^{-n}$ in $\mathcal L$ is canceled by the factor
$\lambda^{n/2}$, since $\lambda=C_\alpha R^2/\delta^2$. By the
formula for $G(x,a)$, and after absorbing fixed powers of $R$ and
$\varepsilon$ into the exponential, this gives
\[
 \int_{B_4}u^2(x,0)e^{-R^2|x|^2/(4\varepsilon)}\,dx
 \geq e^{-NR^2\log(1/\varepsilon)}.
\]
This proves part~(i).

	We now turn to the proof of (ii). We observe that \eqref{iet3} also implies, for a larger $N$,
	\[
	2a\int |\nabla w(x, 0)|^2 G(x,a) + \frac{n}{2} \int w(x,0)^2 G(x,a) \leq NR^2 \int w(x, 0)^2 G(x, a), \]
	for $a \leq  \frac{1}{12 NR^2}$. Here $N$ is enlarged, if necessary, so that this range is contained in $a\leq\rho^2/(16\lambda)$, the range used in \eqref{iet3}.

	 Lemma \ref{do} thus gives for $r < 1/2$,
	\[
	\int_{B_{2r}} u^2(x,0) \, dx \le e^{NR^2} \int_{B_{r}} u^2(x,0) \, dx.
	\]
	By iteration, we obtain
	\[
	\int_{B_{1}} u^2(x,0) \, dx \le e^{2NR^2\log(1/r)} \int_{B_{r}} u^2(x,0) \, dx.
	\]
	Combined with the hypothesis $\|u(\cdot, 0)\|_{L^2(B_\rho)} \ge \zeta R^{-n/2}$, this inequality proves (ii), thus completing the proof of the lemma.
\end{proof}
With Lemma \ref{scaleL} in hand, we can now present the proof of Theorem \ref{main1}.

\begin{proof}[Proof of Theorem \ref{main1}]
    We first normalize the time interval. Set $\tau=\min\{1,T/4\}$
    and define
    \[
        \widetilde u(x,t)=u(\sqrt{\tau}\,x,\tau t),
        \qquad
        \widetilde V(x,t)=\tau V(\sqrt{\tau}\,x,\tau t).
    \]
    Then $\widetilde u_t+\Delta\widetilde u
    =\widetilde V\widetilde u$ on $\mathbb R^n\times[0,4]$,
    and $\widetilde u$ satisfies the same growth bound as $u$.
    Moreover,
    \[
        \|\widetilde V\|_{L^{p,q}(\mathbb R^n\times[0,4])}
        \leq \tau^{1-\frac{n}{2p}-\frac1q}
              \|V\|_{L^{p,q}(\mathbb R^n\times[0,T])}.
    \]
    We extend $\widetilde V$ by zero for $t>4$. Thus
\[
    \|\widetilde V\|_{L^{p,q}(\mathbb R^n\times[0,\infty))}
    = \|\widetilde V\|_{L^{p,q}(\mathbb R^n\times[0,4])}.
\]    
    With $L=\tau^{-1/2}$, we have
    \[
        \|\widetilde u(\cdot,0)\|_{L^2(B_L)}
        =\tau^{-n/4}\|u(\cdot,0)\|_{L^2(B_1)}.
    \]
    In the argument below we write $u$ and $V$ for the normalized
    solution and potential, and return to the original variables
    at the end.

	We choose $\zeta$ such that $0<\zeta\leq\min\{1,\|u(\cdot,0)\|_{L^2(B_L)}\}$.  Set $M_1=25M+\log(\max\{1,M\})$. We let $N$ and $\rho$ be as in
Lemma~\ref{scaleL}, with growth constant $M_1$. Given $y \in \mathbb{R}^n$ with $|y|>\max\{N,L\}$, we choose $R$ such that $R \rho = 2|y|$, and define
	\[
	u_R(x,t) = u(Rx+y, R^2t).
	\]
	Then $u_R$ solves the equation in $\mathcal Q_R$
	\[
	\Delta u_R + \partial_t u_R = R^2 V(Rx+y, R^2t) u_R.
	\]
	For $x\in B_4$, the relation $R\rho=2|y|$ and the bound
$\rho\leq1$ give $|Rx+y|\leq 4R+|y|\leq5R$. Hence, for $R\geq1$,
\[
    \|u_R\|_{L^\infty(\mathcal Q_R)}
    \leq Me^{25MR^2}\leq e^{M_1R^2}.
\]	Moreover, by a change of variables, the definition of $R$ and the inclusion $B_L \subset B_{2|y|}(y)$, we obtain
	\[
	R^{n/2} \|u_R(\cdot,0)\|_{L^2(B_\rho)} = \|u(\cdot,0)\|_{L^2(B_{2|y|}(y))} \ge \|u(\cdot,0)\|_{L^2(B_L)} \ge \zeta.
	\]
	We can thus apply (i) in Lemma \ref{scaleL} to $u_R$, obtaining
	\[
	\int_{B_4} u_R^2(x, 0) e^{-R^2|x|^2/4\ve} \, dx \ge e^{-NR^2 \log(1/\ve)}
	\]
	which in turn is  equivalent to
	\begin{align}
		\int_{B_4} u^2(Rx+y, 0) e^{-R^2|x|^2/4\ve} \, dx \ge e^{-NR^2 \log(1/\ve)}.
	\end{align}
	By the change of variables $z = Rx+y$ (so that $x = (z-y)/R$), this becomes
	\begin{align}\label{tyu}
		\int_{B_{8|y|/\rho}(y)} u^2(z, 0) e^{-|z-y|^2/4\ve} \, dz \ge \frac{R^n}{2} e^{-NR^2 \log(1/\ve)}.
	\end{align}
	 To proceed, we partition the domain of integration as follows  $$B_{8|y|/\rho}(y) = B_{|y|/2}(y) \cup \{z : 8|y|/\rho \ge |z-y| \ge |y|/2\}.$$ In the second region $\tilde B \overset{def}=\{z : 8|y|/\rho \ge |z-y| \ge |y|/2\}$, we use the bound $e^{-|z-y|^2/4\ve} \le e^{-|y|^2/16\ve} = e^{-R^2\rho^2/64\ve}$, whereas in the first region $B_{|y|/2}(y)$, we use  $e^{-|z-y|^2/4\ve} \le 1$. Using these bounds in \eqref{tyu}, along with the Tychonoff type bound $|u(x,t)| \leq Me^{M |x|^2}$, we deduce
	\begin{align}
		\frac{R^n}{2} e^{-NR^2 \log(1/\ve)} &\le \int_{B_{|y|/2}(y)} u^2(z, 0) \, dz + \int_{\tilde B} M^2 e^{2M |z|^2} e^{-R^2\rho^2/64\ve} \, dz \\
		&\le \int_{B_{|y|/2}(y)} u^2(z, 0) \, dz + \int_{\tilde B} M^2 e^{50 M R^2} e^{-R^2\rho^2/64\ve} \, dz \notag\\
				&\le \int_{B_{|y|/2}(y)} u^2(z, 0) \, dz + C_n R^n e^{-R^2\rho^2/65\ve}\ \text{(for a small enough $\ve$ depending on $M$ and $\rho$ )}.\notag\\
	\end{align}
	In the second inequality above we have used the fact that, for $z \in \tilde B$, one has $|z| \leq \frac{8 |y|}{\rho} + |y| \leq 4R + R\rho/2\leq 5 R$ and thus $e^{2M |z|^2} \leq e^{50 M R^2}$.
	Rearranging the terms, we see that
	\begin{align*}
	\frac{R^n}{2} e^{-NR^2 \log(1/\ve)} - C_n R^n e^{-R^2\rho^2/65\ve} &= R^n e^{-NR^2 \log(1/\ve)} \left(\frac12 - C_ne^{-\frac{R^2}{\ve} \left(\frac{\rho^2}{65} - N\ve \log(1/\ve)\right)} \right)\\
	& \ge \frac{R^n e^{-NR^2 \log(1/\ve)}}{4} \ge e^{-NR^2 \log(1/\ve)}
	\end{align*}
	provided that $\ve$ is sufficiently small. Consequently, we obtain
	\begin{align}
		e^{-NR^2 \log(1/\ve)} \le \int_{B_{|y|/2}(y)} u^2(z, 0) \, dz.
	\end{align}
	Substituting $R = 2|y|/\rho$, and fixing a small value of $\ve$, we obtain the desired estimate
	$$e^{-N|y|^2 } \le \int_{B_{|y|/2}(y)} u^2(z, 0) \, dz.$$
	This gives \eqref{estdes1} in the normalized variables.

	Next, applying (ii) in Lemma \ref{scaleL} to $u_R$ with $r = 1/R$, we find
\[
R^{-n} \int_{B_1(y)}u^2(\cdot,0) = \int_{B_{1/R}}u_R^2(\cdot,0) \ge e^{-NR^2 \log(NR)}.
	\]
  Substituting $R=2|y|/\rho$, we obtain
 \[
\int_{B_1(y)}u^2(\cdot,0) \ge e^{-N|y|^2 \log(N^2|y|)}.
 \]
The estimate \eqref{estdes2} thus holds in the normalized variables.

To return to the original variables, apply the two bounds above
at $Y=y/\sqrt\tau$, where $y$ is the original center. The ball
$B_{|Y|/2}(Y)$ becomes $B_{|y|/2}(y)$, and the unit ball $B_1(Y)$
becomes $B_{\sqrt\tau}(y)\subset B_1(y)$. The change of variables
in the integrals contributes $\tau^{n/2}$. Thus, after enlarging
$N$ to absorb this factor and the factors from
$|Y|=|y|/\sqrt\tau$ in the exponents, we obtain
\eqref{estdes1} and \eqref{estdes2} in the original variables.
This completes the proof of the theorem.

\end{proof}

\begin{proof}[Proof of Corollary \ref{main2}]
Suppose, by contradiction, that $u(\cdot, 0) \not\equiv 0$. By time-slice unique continuation
\cite[the UCP statement following Theorem~2]{KT}, we have
$u(\cdot,0)\not\equiv0$ in $B_1$. Then Theorem \ref{main1} implies that \eqref{estdes1} holds, and this contradicts the assumption $|u(x,0)| \leq Ce^{-|x|^{2+\ve}}$. Therefore, $u(\cdot, 0) \equiv 0$. 

\end{proof}

\section{Appendix}
We prove the interior regularity estimate used in Lemma~\ref{enl}.
Following the compactness approach in \cite{Ca}, we first prove a
comparison lemma (Lemma~\ref{closeness}), obtain a one-scale affine
approximation (Lemma~\ref{linear}), and iterate it
(Lemma~\ref{lseq}). Theorem~\ref{grad_est} then gives the gradient
H\"older estimate from which Lemma~\ref{enl} follows.

	With $(p,q)$ satisfying \eqref{pq}, let
\begin{equation}\label{defa}
\alpha=
\begin{cases}
    1-\dfrac np-\dfrac2q, & (p,q)\neq(\infty,\infty),\\[4pt]
    \dfrac12, & (p,q)=(\infty,\infty).
\end{cases}
\end{equation}

Compared with the assumptions on $A$ in Theorem \ref{main}, in this section we work under the more general assumptions that $A\in H^{\alpha}(Q_1)$ and $V\in L^{p,q}(Q_1)$. We refer to \cite[Chapter 4]{Li} for the precise definition of the spaces $H^{\alpha}$ (and, more generally, $H^{k,\alpha}$).

\begin{dfn}
We say that $u\in L^{2,\infty}(Q_1)$, with $\nabla u\in L^2(Q_1)$, is a weak solution of
\begin{align}\label{aeq}
u_t+\D(A(x,t)\nabla u)=Vu+\D(F)+f,
\end{align}
if, for every $\phi\in C_c^\infty(B_1\times(0,1))$, we have
\begin{align}\label{adef_sol}
-\int_{Q_1}u\phi_t-\int_{Q_1}\langle A\nabla u,\nabla\phi\rangle
=\int_{Q_1}Vu\phi-\int_{Q_1}\langle F,\nabla\phi\rangle+\int_{Q_1}f\phi.
\end{align}
\end{dfn}

\begin{thrm}\label{grad_est}
Let $u$ be a weak solution of \eqref{aeq} (i.e., with $f,F\equiv 0$), where $V\in L^{p,q}(Q_1)$ and $A\in H^\alpha(Q_1)$, with $\alpha$ as in \eqref{defa}. Then $u\in H^{1+\alpha}(Q_{1/2})$, and
\[
\|u\|_{H^{1+\alpha}(Q_{1/2})}
\leq C (1+\|V\|_{p,q})^m\|u\|_{L^2(Q_1)},
\]
where $C=C(n,p,q,\Lambda,\|A\|_{H^\alpha})$ and $m=m(n,p,q)>0$.
\end{thrm}

Theorem \ref{grad_est} in particular implies the estimate in Lemma \ref{enl}. Its proof is based on compactness arguments which have their roots in the fundamental work of Caffarelli \cite{Ca}. We begin with the following compactness lemma for solutions to the more general equations of the form \eqref{aeq}.

\begin{lemma}\label{closeness}
Let $u$ be a solution of \eqref{aeq} satisfying $\|u\|_{L^2(Q_1)}\leq 1$. Then, for every $\eps>0$, there exists $\delta>0$ such that, whenever
\begin{align}\label{delta}
\|f\|_{L^{p,q}(Q_1)}
+\|V\|_{L^{p,q}(Q_1)}
+\|F\|_{L^\infty(Q_1)}
+\sup_{Q_1}|A(x,t)-I|
\leq\delta,
\end{align}
there exists a function $v$ satisfying $v_t+\Delta v=0$ in $Q_{1/2}$ such that
\begin{equation}\label{close}
\int_{Q_{1/2}}|u-v|^2\leq\eps.
\end{equation}
\end{lemma}

\begin{proof}
We argue by contradiction. Suppose that there exists $\eps_0>0$ such that \eqref{close} fails for every $\delta>0$. Then, for each $k$, there exists a tuple $(u_k,A_k,V_k,F_k,f_k)$ satisfying
\begin{align}\label{contr}
& (u_k)_t+\D(A_k(x,t)\nabla u_k)
=V_ku_k+\D(F_k)+f_k,\notag\\
&\int_{Q_1}u_k^2\leq 1,\qquad
\|f_k\|_{L^{p,q}(Q_1)}
+\|V_k\|_{L^{p,q}(Q_1)}
+\|F_k\|_{L^\infty(Q_1)}
+\sup_{Q_1}|A_k(x,t)-I|
\leq\frac1k,
\end{align}
such that, for every $v$ satisfying $v_t+\Delta v=0$ in $Q_{1/2}$,
\begin{equation}\label{cont1}
\int_{Q_{1/2}}|u_k-v|^2\geq\eps_0.
\end{equation}

By the standard energy inequality and \eqref{contr}, we have
\[
\|\nabla u_k\|_{L^2(Q_{3/4})}\leq C(n).
\]
Furthermore, by the De Giorgi--Nash--Moser estimate, as in \cite{AS}, we obtain, for some $\beta>0$,
\[
\|u_k\|_{H^\beta(Q_{1/2})}\leq C(n).
\]
Consequently, possibly passing to a subsequence, there exists $u_\infty\in L^{2,\infty}(Q_{1/2})$, with $\nabla u_\infty\in L^2(Q_{1/2})$, such that
\[
u_k\longrightarrow u_\infty\quad\text{uniformly in }Q_{1/2},
\qquad
\nabla u_k\rightharpoonup\nabla u_\infty
\quad\text{weakly in }L^2(Q_{1/2}).
\]

Passing to the limit as $k\to\infty$ in
\[
-\int_{Q_{1/2}}u_k\phi_t
-\int_{Q_{1/2}}\langle A_k\nabla u_k,\nabla\phi\rangle
=\int_{Q_{1/2}}V_ku_k\phi
-\int_{Q_{1/2}}\langle F_k,\nabla\phi\rangle
+\int_{Q_{1/2}}f_k\phi,
\]
for $\phi\in C_c^\infty(B_{1/2}\times(0,1/4))$, we obtain
\[
-\int_{Q_{1/2}}u_\infty\phi_t
-\int_{Q_{1/2}}\langle\nabla u_\infty,\nabla\phi\rangle=0.
\]
Thus, $u_\infty$ satisfies
\[
(u_\infty)_t+\Delta u_\infty=0
\]
in $Q_{1/2}$. This contradicts \eqref{cont1} for sufficiently large $k$, upon taking $v=u_\infty$. This completes the proof.
\end{proof}

Following Lemma \ref{closeness}, we now establish an affine approximation at the first dyadic scale.

\begin{lemma}\label{linear}
Let $\alpha$ be as in \eqref{defa}. There exist
$\delta,\lambda\in(0,1)$, depending only on $n,p,q$ and $\Lambda$,
and a constant $C=C(n)>0$ with the following property. For every
weak solution $u$ of \eqref{aeq} satisfying
$\|u\|_{L^2(Q_1)}\leq1$ and \eqref{delta} with this choice of
$\delta$, there exists an affine function
\[
    \ell(x)=\mathcal A+\langle\mathcal B,x\rangle
\]
such that
\[
    \frac{1}{\lambda^{n+2}}
    \int_{Q_\lambda}|u(x,t)-\ell(x)|^2\,dx\,dt
    \leq\lambda^{2+2\alpha},
    \qquad
    |\mathcal A|+|\mathcal B|\leq C.
\]
\end{lemma}
\begin{proof}
Let $0<\epsilon<1$ be arbitrary. By Lemma \ref{closeness}, there exist $\delta(\epsilon)>0$ and a smooth function $v$ satisfying $v_t+\Delta v=0$ in $Q_{1/2}$, such that, whenever \eqref{delta} holds, we have
\begin{align}\label{clo}
\int_{Q_{1/2}}|v-u|^2<\epsilon.
\end{align}

Since $v$ is smooth, we can define
\[
\ell(x)=v(0,0)+\langle \nabla v(0,0), x \rangle
=\mathcal{A}+\langle \mathcal{B}, x \rangle.
\]
Moreover, by the interior regularity estimates for solutions of the heat equation,
\[
|v(0,0)|+|\nabla v(0,0)|
\leq C_n\|v\|_{L^2(Q_{1/2})}.
\]
On the other hand, \eqref{clo} and the assumption $\|u\|_{L^2(Q_1)}\leq 1$ imply that
\begin{equation}\label{univ}
\int_{Q_{1/2}}|v|^2
\leq 2\int_{Q_{1/2}}|u-v|^2
+2\int_{Q_{1/2}}|u|^2
\leq 2\epsilon+2\leq 4.
\end{equation}
Consequently,
\[
|\mathcal{A}|+|\mathcal{B}|\leq C_n.
\]
By the triangle inequality, we have
\begin{align*}
\frac{1}{\lambda^{n+2}}\int_{Q_\lambda}|u-\ell(x)|^2
&\leq \frac{2}{\lambda^{n+2}}\int_{Q_\lambda}|u-v|^2
+\frac{2}{\lambda^{n+2}}\int_{Q_\lambda}|v-\ell(x)|^2.
\end{align*}
Now, for any $(x,t)\in Q_{1/4}$, the mean value theorem and Taylor's theorem give
\begin{align*}
|v(x,t)-\ell(x)|
&\leq |v(x,t)-v(x,0)|\\
&\quad+|v(x,0)-v(0,0)-\langle \nabla_xv(0,0), x \rangle|\\
&\leq |v_t(x,\xi_1)||t|+C_n|x|^2\\
&\leq C_n(|x|^2+|t|),
\end{align*}
for some $\xi_1$ between $t$ and $0$, where the last inequality follows from the interior regularity estimates for the heat equation together with \eqref{univ}.

Thus, using \eqref{clo}, for $\lambda<1/4$, we obtain
\begin{align*}
\frac{1}{\lambda^{n+2}}\int_{Q_\lambda}|u-\ell(x)|^2
&\leq \frac{2\epsilon}{\lambda^{n+2}}
+\frac{4C_n^2}{\lambda^{n+2}}
\int_{Q_\lambda}(|x|^4+|t|^2)\\
&\leq \frac{2\epsilon}{\lambda^{n+2}}
+8C_n^2|Q_1|\lambda^4.
\end{align*}

We first choose $0<\lambda<1/4$ sufficiently small so that
\[
8C_n^2|Q_1|\lambda^4
\leq \frac{\lambda^{2+2\alpha}}{2}.
\]
Having fixed $\lambda$, we then choose $\epsilon>0$ sufficiently small so that
\[
\frac{2\epsilon}{\lambda^{n+2}}
\leq \frac{\lambda^{2+2\alpha}}{2}.
\]
This determines $\delta$, and completes the proof.
\end{proof}
 \begin{lemma}\label{lseq}
Let $\alpha$ be as in \eqref{defa}, and let $\lambda$ be as in
Lemma~\ref{linear}. There exists $\delta_0>0$, depending only
on $n,p,q$ and $\Lambda$, with the following property. Let $u$
be a weak solution of \eqref{aeq} with $f=F=0$ and
$\|u\|_{L^2(Q_1)}\leq1$. Assume that
\[
    \sup_{(x,t)\in Q_1\setminus\{(0,0)\}}
    \frac{|A(x,t)-I|}{|x|^\alpha+|t|^{\alpha/2}}
    +\|V\|_{L^{p,q}(Q_1)}
    \leq\delta_0.
\]
Then there exists a sequence of affine functions
$\ell_k(x)=a_k+\langle b_k,x\rangle$, with $\ell_0=0$, such
that, for every $k\geq0$,
\begin{equation}\label{ind}
    \frac{1}{\lambda^{k(n+2)}}
    \int_{Q_{\lambda^k}}|u(x,t)-\ell_k(x)|^2\,dx\,dt
    \leq\lambda^{k(2+2\alpha)}
\end{equation}
and
\begin{equation}\label{akk1}
    |a_{k+1}-a_k|\leq C\lambda^{k(1+\alpha)},
    \qquad
    |b_{k+1}-b_k|\leq C\lambda^{k\alpha},
\end{equation}
where $C$ is the constant in Lemma~\ref{linear}.
\end{lemma}

 \begin{proof}
 	We prove the lemma by induction on $k$. For $k=0$, take $\ell_0(x)=0$. Then
 	$$\int_{Q_1}|u|^2\leq 1,$$
 	and hence the estimate \eqref{ind} holds for $k=0$.

 	Assume now that the result holds for $k=0,1,\ldots,i$. We claim that it also holds for $k=i+1$. To see this, we define
 	$$\tilde{u}(x,t):=\frac{u(\lambda^i x,\lambda^{2i}t)-\ell_i(\lambda^i x)}{\lambda^{i(1+\alpha)}}.$$ Then $\tilde{u}$ is a weak solution of
 	\begin{align}
 		\p_t\tilde{u}+\D(A(\lambda^i x,\lambda^{2i}t)\nabla\tilde{u}) =\operatorname{div}(F)+\tilde V\tilde u +f
 		\quad \text{in }Q_1,
 	\end{align}
 	where the vector field $F$ is given by $\lambda^{i(1+\alpha)}F=(I-A(\lambda^i x,\lambda^{2i}t))\nabla_x\ell_i(\lambda^i x)$, $$
 	\tilde V(x,t) =\lambda^{2i}V(\lambda^i x,\lambda^{2i}t) \ \text{and} \ f=\lambda^{-i(1+\alpha)}\tilde V(x,t)\ell_i
 	.$$ By the induction hypothesis \eqref{ind} and a change of variables, we have
 	$\|\tilde u\|_{L^2(Q_1)}\leq 1$. We next estimate the quantities appearing in the right-hand side of this equation.
	
\noindent \textbf{Bound for $\tilde V$:}
By the definition of $\tilde V$ and a change of variables,
\begin{align*}
    \|\tilde V\|_{L^{p,q}(Q_1)}
    &= \lambda^{i(2-\frac np-\frac2q)}
       \|V\|_{L^{p,q}(Q_{\lambda^i})}\\
    &\leq \lambda^{i(1+\alpha)}
       \|V\|_{L^{p,q}(Q_{\lambda^i})}
    \leq \delta_0.
\end{align*}
Here we used \eqref{defa} and $0<\lambda<1$.

\noindent \textbf{Bound for $f$:}
 By the induction hypothesis \eqref{akk1}, together with $a_0=b_0=0$, we have
\[
|a_i|+|b_i|\leq C.
\]
Consequently,
\[
||\ell_i(\lambda^i\cdot)||_{L^\infty(B_1)}
\leq C.
\]
Combining this with the preceding estimate, we obtain
\[
\begin{aligned}
||f||_{L^{p,q}(Q_1)}
&\leq \lambda^{-i(1+\alpha)}
||\ell_i(\lambda^i\cdot)||_{L^\infty(B_1)}
||\tilde V||_{L^{p,q}(Q_1)}\\
&\leq C\lambda^{-i(1+\alpha)}
\lambda^{i(1+\alpha)}
||V||_{L^{p,q}(Q_{\lambda^i})}\\
&\leq C\delta_0.
\end{aligned}
\]
 
\noindent \textbf{Bound for $F$:}
 By the assumption on $A$, we have
$|I-A(\lambda^i x,\lambda^{2i}t)| \leq \delta_0\lambda^{i\alpha}.$ Also,
 $\nabla_x\ell_i(\lambda^i x)=\lambda^i b_i.$ Thus, recalling that $|b_i|\leq C$, we obtain
 \begin{align*}
 ||F||_{L^{\infty}(Q_1)} &=\lambda^{-i(1+\alpha)}\sup_{Q_1}|(I-A(\lambda^i x,\lambda^{2i}t))\nabla_x\ell_i(\lambda^i x)|\\ & \le (\lambda^{-i(1+\alpha)})(\delta_0\lambda^{i\alpha})(C\lambda^{i})= C\delta_0.
 \end{align*}
We now choose $\delta_0>0$ such that $$C\delta_0 \le \delta,$$ where $\delta$ is the constant in Lemma \ref{linear}. We can thus apply Lemma \ref{linear} to $\tilde u$, and conclude that there exists  $\ell(x) =\mathcal A+ \langle \mathcal B, x \rangle$ with $|\mathcal{A}| + |\mathcal{B}| \leq C$ such that
\begin{align*}
	\frac{1}{\lambda^{n+2}} \int_{Q_{\lambda}} |\tilde u(x,t)-\ell(x)|^2 \leq \lambda^{2+2\alpha}.
\end{align*}
Recalling the definition of $\tilde u$, this gives
\begin{align*}
	\frac{1}{\lambda^{n+2}\lambda^{2i(1+\alpha)}} \int_{Q_{\lambda}} |u(\lambda^{i}x,\lambda^{2i} t)-\ell_{i}(\lambda^i x)-\lambda^{i(1+\alpha)}\ell(x)|^2 \leq \lambda^{2+2\alpha}.
\end{align*}
After a change of variables, we obtain
\begin{align*}
	\frac{1}{\lambda^{n+2}\lambda^{i(n+2)}} \int_{Q_{\lambda^{i+1}}} |u(x,t)-\ell_{i+1}( x)|^2 \leq \lambda^{(i+1)(2+2\alpha)},
\end{align*}
where we have defined 
\[
\ell_{i+1}(x):=\ell_i(x)+\lambda^{i(1+\alpha)}\bigl(\mathcal A+\langle\mathcal B,\lambda^{-i}x\rangle\bigr)=a_{i+1}+\langle b_{i+1},x\rangle,
\]
with $a_{i+1}=a_i+\lambda^{i(1+\alpha)}\mathcal A$ and $b_{i+1}=b_i+\lambda^{i\alpha}\mathcal B.$ Since $|\mathcal A|+|\mathcal B|\leq C$, we find
\[
|a_{i+1}-a_i|\leq C\lambda^{i(1+\alpha)},
\qquad
|b_{i+1}-b_i|\leq C\lambda^{i\alpha}.
\]
Thus, both \eqref{ind} and \eqref{akk1} hold for $k=i+1$, and this completes the induction and the proof.

 \end{proof}
 
\begin{proof}[ Proof of Theorem \ref{grad_est}.]

By considering the rescaled function
\[
v(x,t)=\frac{u(\gamma x,\gamma^2t)}
{\gamma^{-\frac{n+2}{2}}\|u\|_{L^2(Q_1)}},
\]
with $\gamma=c(1+\|V\|_{p,q})^{-\frac{1}{1+\alpha}}$ and $c>0$ small depending on $n$, $\Lambda$ and $\|A\|_{H^\alpha}$, and after a linear change of variables which makes $A(0,0)=I$, we may assume that $u$ satisfies the hypotheses of Lemma \ref{lseq}. When we scale back, this normalisation produces the factor $(1+\|V\|_{p,q})^m$ in Theorem \ref{grad_est}. Consequently, there exists a sequence of affine functions
\[
\ell_k(x)=a_k+\langle b_k, x \rangle
\]
satisfying \eqref{ind} and \eqref{akk1}.

We note that \eqref{akk1} implies that the sequences $\{a_k\}$ and $\{b_k\}$ converge to some limits $a_\infty$ and $b_\infty$, respectively. Moreover,
\begin{equation}\label{dyad}
|a_\infty-a_k|\leq C\lambda^{k(1+\alpha)},
\qquad
|b_\infty-b_k|\leq C\lambda^{k\alpha}.
\end{equation}
Letting
\[
\ell_\infty(x)=a_\infty+\langle b_\infty, x \rangle,
\]
using \eqref{dyad}, we therefore have
\[
\sup_{x\in B_{\lambda^k}}
|\ell_\infty(x)-\ell_k(x)|
\leq C\lambda^{k(1+\alpha)}.
\]
Combining this with \eqref{ind}, we obtain
\[
\frac{1}{\lambda^{k(n+2)}}
\int_{Q_{\lambda^k}}
|u(x,t)-\ell_\infty(x)|^2
\leq C\lambda^{2k(1+\alpha)}.
\]
By a standard dyadic argument, this yields
\begin{equation}\label{ind1}
\frac{1}{r^{n+2}}
\int_{Q_r}|u(x,t)-\ell_\infty(x)|^2
\leq Cr^{2+2\alpha}
\end{equation}
for every $r\in(0,1)$.

In particular, \eqref{ind1} gives an affine approximation of order $(1+\alpha)$ at the origin. Since $A\in H^\alpha$, the same argument can be applied after translating the equation to any interior point, and it gives the corresponding uniform affine approximation estimates in $Q_{1/2}$. The desired gradient H\"older estimate then follows from the standard Campanato characterisation of H\"older spaces.  Scaling back to the original variables introduces only fixed
powers of $\gamma^{-1}$, which yields the polynomial dependence
on $\|V\|_{p,q}$ in \eqref{eniq}.
\end{proof}

\textbf{Declaration on the use of AI tools:}  ChatGpt (Open AI) was used as an editorial and computational aid. Its use was limited
to reorganizing portions of the manuscript, improving the exposition,
and checking some algebraic
computations. The mathematical problems, ideas, results, and arguments
are exclusively the work of the authors, who assume full responsibility for the manuscript.

\end{document}